\documentclass[12pt, reqno]{amsart}
\usepackage[utf8]{inputenc}
\usepackage{url}
\usepackage{amsmath,color}
\usepackage{amsfonts}
\usepackage{amssymb}
\usepackage{amsthm}
\usepackage{multirow}
\usepackage{graphicx} 
\usepackage{lipsum}

\newcommand{\kommentar}[1]{}
\newtheorem{theorem}{Theorem}
\newtheorem{remark}[theorem]{Remark}
\newtheorem{lemma}[theorem]{Lemma}

\newtheorem{proposition}[theorem]{Proposition}

\numberwithin{equation}{section}
\numberwithin{theorem}{section}

\newcommand{\sym}{\mathrm{sym}^2}

\newcommand{\cD}{\mathcal D}

\numberwithin{equation}{section}

\def\sumh{\sideset{}{^h}\sum}

\newcommand{\fixmehide}[1]{}
\newcommand{\fixmelater}[1]{}
\newcommand{\fixmedone}[1]{}
\newcommand{\fixmehidden}[1]{}

\allowdisplaybreaks

\begin{document}

\author{Hung M. Bui, Alexandra Florea and Micah B. Milinovich}
\address{Department of Mathematics, University of Manchester, Manchester M13 9PL, UK}
\email{hung.bui@manchester.ac.uk}
\address{UC Irvine, Mathematics Department, Rowland Hall, Irvine 92697, USA}
\email{floreaa@uci.edu}
\address{Department of Mathematics, University of Mississippi, University, MS 38677 USA}
\email{mbmilino@olemiss.edu}

\title[Positivity of the central values of symmetric square $L$--functions]{On the positivity of the central values of \\ symmetric square $L$--functions}

\begin{abstract} 
We obtain unconditional lower bounds for the
proportion of strictly positive central values in the family of symmetric square 
$L$--functions attached to level-one holomorphic
Hecke eigenforms $f$. We prove that $L(1/2,\operatorname{sym}^2 f)>0$
for a proportion of at least $2/3$ of the family with Petersson harmonic weights, and on average over the weight. To our knowledge, this is the first unconditional result using moments to show that a positive proportion of central values are positive in a family of $L$--functions of degree greater than one for which nonnegativity is not known by other methods.
\end{abstract}

\maketitle

\section{Introduction}
In this paper, we study the central values of symmetric square $L$--functions, $L(1/2,\text{sym}^2 f)$, where $f$ ranges over the family of normalized holomorphic Hecke eigenforms of level one. A folklore conjecture is that $L(1/2,\text{sym}^2 f)\ne 0$ for such $f$. This is due to a general philosophy that, apart from obvious obstructions such as the functional equation of the $L$--function having root number $-1$, vanishing at the central point encodes deep arithmetical information and  $L(1/2,\text{sym}^2 f)$ is not known to be a special value with arithmetic significance. 

Since it is known that $L(1,\text{sym}^2 f)>0$, the Grand Riemann Hypothesis (GRH) and the conjecture that $L(1/2,\text{sym}^2 f)\ne 0$ imply $L(1/2,\text{sym}^2 f) > 0$. Our main result shows that this positivity holds for at least two-thirds of the $L$--functions in the family.


Under GRH, Iwaniec, Luo, and Sarnak \cite{ILS} showed that the proportion of forms of weight at most $K$ for which $L(1/2,\text{sym}^2 f)\neq 0$ is at least $8/9$. Since GRH implies that these central values are nonnegative, this gives the same conditional lower bound for the proportion of strictly positive values.
Unconditionally, Khan \cite{Kh} proved a nonvanishing proportion of at least $19/27 \approx 0.7037$, using Petersson harmonic weights and a smooth average over the weight. Balkanova and Frolenkov \cite{BF} improved this bound to $1685/2197 \approx 0.7669$. Blomer \cite{Blomer} also proved that $L(1/2,\text{sym}^2 f)\neq 0$ for a positive proportion of forms $f$ with fixed weight and prime level $N$, as $N \to \infty$.


Throughout the paper, we let $\Phi\in C_0^{\infty}((0,\infty))$ be a nonnegative function that is not identically zero. Let $H_{2k}$ denote the set of all normalized holomorphic Hecke eigenforms $f$ with weight $2k$ and level $1$, and let $\sum_{f\in H_{2k}}^{h}$ denote the harmonic average over $H_{2k}$ defined as in \eqref{harmonicaverage}. 

We shall prove the following theorem.

\begin{theorem}
\label{thm2}
   For any fixed $0 \leq \eta <16/3$ and $K$ sufficiently large, we have 
\[
\sum_k\Phi\Big(\frac{k}{K}\Big)
\sumh_{\substack{f\in H_{2k}\\
      L(\frac12,\operatorname{sym}^2 f)>\eta}} \!\!\!\!\!\! 1 \
>
\left( \frac{2}{3} -\frac{ \eta}{8}\right)
\sum_k\Phi\Big(\frac{k}{K}\Big)\,\sumh_{f\in H_{2k}}1.
\]
\end{theorem}

 The study of the nonnegativity of central values of $L$--functions has a long history. The work of Waldspurger \cite{W} and of Kohnen and Zagier \cite{KZ} established nonnegativity for central values of holomorphic modular forms and their quadratic twists by relating them to squares of Fourier coefficients of half-integral weight forms (see also \cite{Guo} and \cite{KatokSarnak}). Lapid and Rallis \cite{LR} proved a general nonnegativity theorem for representations of symplectic type: if $\pi$ is a cuspidal automorphic representation of $\mathrm{GL}_{2n}$ over a number field and its exterior-square $L$--function has a pole at $s=1$, then $L(1/2,\pi)\geq 0$. For the family of quadratic Dirichlet $L$--functions, Conrey and Soundararajan \cite{CSound} proved that $L(\sigma,\chi_{-8d})>0$ throughout $0\leq\sigma\leq1$ for at least $20\%$ of positive odd squarefree integers $d$. 

\kommentar{\begin{remark}
\emph{Proving Theorem \ref{thm2} above uses mollifiers (for the precise definition, see equation \eqref{moll2}). With a more general mollifier than the one used in the proof (namely, by taking $P(x)$ in equation \eqref{pdef} to have $\deg(P)=4$), the proportion can be improved to $0.6675$.}
\end{remark}}

Keating and Snaith \cite{KS} conjectured that the logarithms of central
$L$--values have a Gaussian distribution whose mean and variance depend
on the symmetry type of the family. For the symplectic family
$L(s,\operatorname{sym}^2 f)$ in the weight aspect, their conjecture predicts that, as $f$
ranges over level-one Hecke eigenforms of weight $2k$ with $k\leq K$,
one has that
$$
Z_f:=\frac{\log |L(\tfrac12,\operatorname{sym}^2 f)|
                 -\tfrac12\log\log k}{\sqrt{\log\log k}}
$$
converges in distribution to a standard Gaussian as $K\to\infty$. Assuming GRH, Radziwi{\l}{\l} and Soundararajan \cite{RS24} proved that, for a fixed elliptic curve $E /\mathbb{Q}$ of conductor $N$ and for every fixed $\delta>0$, at least $1/4$ of the quadratic twists $E_d$ with root number $+1$ and fundamental discriminant $d$ coprime to $2N$ satisfy $(\log |d|)^{-1/2-\delta}<L(1/2,E_d)<(\log |d|)^{-1/2+\delta}$.
They also observed
that their method, combined with the one-level density theorem of
Iwaniec, Luo, and Sarnak \cite{ILS}, gives the corresponding lower
bound for symmetric squares under GRH; namely, for every fixed $a<b$, the density of forms with $a<Z_f<b$ is at least
$\tfrac89(2\pi)^{-1/2}\int_a^b e^{-u^2/2}\,du$.
Lesesvre and Suriajaya \cite{LS} subsequently gave a general framework
of this connection between the one-level density of zeros and central values for any family of $L$--functions. In
particular, assuming GRH, one has that
$L(1/2,\operatorname{sym}^2 f)\geq(\log k)^{1/2-\delta}$
for at least $8/9$ of the forms, for every fixed
$0<\delta<1/2$. Our result gives the fixed lower bound
$L(1/2,\operatorname{sym}^2 f)>\eta$ unconditionally
for a proportion greater than $2/3-\eta/8$ of the family when $0\leq\eta<16/3$. 

Our method applies to other symplectic families of $L$--functions, as well. In an earlier version of this manuscript, building upon work of Soundararajan \cite{Sound}, we also proved that $L(1/2,\chi_{8d})>0$ for at least 79\% of the odd squarefree $d$ (without knowledge of GRH for Dirichlet $L$-functions, the method of Conrey and Soundrarajan \cite{CSound} implies a proportion of $20\%$). Since a proof of GRH for Dirichlet $L$--functions was announced \cite{Alp}, and the stronger method of Radziwi{\l}{\l} and Soundararajan \cite{RS24} is available assuming GRH, we decided not to include our theorem for this family of $L$--functions in the paper.

\subsection{Preliminaries and ideas of proof}
Before explaining some of the ideas of proof, we first introduce some notation. For $f\in H_{2k}$, the Fourier expansion of $f$ takes the form
\[
f(z)=\sum_{n\geq 1}\lambda_f(n)n^{k-1/2}e(nz)
\]
with $\lambda_f(1)=1$. The symmetric square $L$--function associated to $f$ is defined as
\[
L(s,\text{sym}^2f)=\zeta(2s)\sum_{n\geq 1}\frac{\lambda_f(n^2)}{n^s}
\]
for $\Re(s)>1$. It has a degree three Euler product
\begin{equation}\label{Eulersym}
L(s,\text{sym}^2f)=\prod_p\bigg(1-\frac{\lambda_f(p^2)}{p^s}+\frac{\lambda_f(p^2)}{p^{2s}}-\frac{1}{p^{3s}}\bigg)^{-1}
\end{equation}
for $\Re(s)>1$. Shimura \cite{Sh} showed that the symmetric square $L$--function $L(s,\text{sym}^2f)$ admits an analytic continuation to all of $\mathbb{C}$, and Gelbart and Jacquet \cite{GJ} showed that $\text{sym}^2 f$ corresponds to a cuspidal automorphic representation of $\mathrm{GL}_3$ over $\mathbb{Q}$.

Let $\mu_{1/2,f}(n)$ denote the Dirichlet coefficients of $L(s,\sym f)^{-1/2}$, i.e.
\[
L(s,\sym f)^{-1/2}=\sum_{n\ge1}\frac{\mu_{1/2,f}(n)}{n^s}
\]
for $\Re(s)>1$. By \eqref{Eulersym}, $\mu_{1/2,f}$ is multiplicative and $\mu_{1/2,f}(p^n)$ is a polynomial in $\lambda_f(p^2)$ of degree $n$. In particular, we have
\begin{equation}\label{mobiussymmetric}
\mu_{1/2,f}(p^n)=\begin{cases}
    -\frac12\lambda_f(p^2) & \text{if } n=1,\\
    \frac12\lambda_f(p^2)-\frac18\lambda_f(p^2)^2 & \text{if } n=2,\\
    -\frac12+\frac14\lambda_f(p^2)^2-\frac{1}{16}\lambda_f(p^2)^3 & \text{if } n=3,
\end{cases}
\end{equation}
and, in general, $|\mu_{1/2,f}(n)|\le d_3(n)$ by Deligne's bound \cite{De}.

Our approach in proving Theorem \ref{thm2} relies on evaluating mollified moments in the family and detects positivity directly at the central point. For each $L$--function in the family, rather than mollifying the $L$--function itself, we
define a real mollifier $\mathcal M$ for $L^{1/2}$. The reason for mollifying $L^{1/2}$ is that the
nonnegativity of $\mathcal M^2$ ensures that $L \mathcal M^2$ can be positive only when $L>0$. The choice of the mollifier is inspired by Selberg \cite{Selberg}. 

To be precise, put $y=K^{2\vartheta}$ with $0<\vartheta<5/32$ fixed, and write
$P_n=P\big(\frac{\log y/n}{\log y}\big)$ for $1\le n\le y$, where
\begin{equation}
\label{pdef}
    P(x)=\sum_{j\in J}a_jx^j
    \end{equation} for a finite set $J$ with $J \subset (9/8,\infty)$ and $a_j\in\mathbb R$.
We define the mollifier
\begin{equation}\label{moll2}
\mathcal{M}(\tfrac12,\sym f)
=\sum_{n\le y}\frac{\mu_{1/2,f}(n)P_n}{\sqrt n}.
\end{equation}
The Cauchy--Schwarz inequality gives a lower bound for the proportion of $L$--functions with positive central values, in terms of the first and second mollified moments, namely $\mathbb E_K[L\mathcal M^2]$ and $\mathbb E_K[L^2\mathcal M^4]$. To count central values greater than $\eta>0$, we also need $\mathbb E_K[\mathcal M^2]$  (see \eqref{cauchy_epsilon}).
We evaluate the mollified moments using previous results about twisted moments due to Khan \cite{Kh} and Balkanova and Frolenkov \cite{BF}.

\subsection{Notation}

We denote by $\sumh$ the harmonic average, i.e. for $F$ a function on $H_{2k}$,
\begin{equation}\label{harmonicaverage}
\sumh_{\substack{f\in H_{2k}}}F(f)=\Gamma(2k-1)\sum_{\substack{f\in H_{2k}}}\frac{F(f)}{(4\pi)^{2k-1}\langle f,f\rangle_1},
\end{equation}
where $\langle f,f\rangle_1$ is the Petersson inner product on $H_{2k}$.
For simplicity of notation, let 
$$
W_K=\sum_k\Phi\Big(\frac kK\Big)\sumh_{f\in H_{2k}} 1, 
$$ and
 define the expected value of the function $F$ defined on $H_{2k}$ by
$$
\mathbb E_K[F]
=\frac{1}{W_K}\sum_k\Phi\Big(\frac kK\Big)\sumh_{f \in H_{2k}} F(f).
$$
Note that from the Petersson trace formula \cite[Proposition 14.5]{IK} with $r=1$ (as in the proof of Proposition~\ref{mainprop1'})
and Poisson summation for $\Phi$ we have
\begin{equation}\label{eq:total-harmonic-weight}
 W_K=K\widetilde\Phi(1)+O(K^{-D})
\end{equation}
for every $D>0$, where $\widetilde\Phi(1)=\int_0^\infty\Phi(u)\,du>0$.

We write $L=L(\tfrac12,\sym f)$,
$\mathcal M=\mathcal M(\tfrac12,\sym f)$, and
$\mathbb P_K(E)=\mathbb E_K[\mathbf1_E]$. For $z>0$, we let $d_z(n)$ denote the generalized divisor
function defined by
$$
  \zeta(s)^z=\sum_{n\geq 1}\frac{d_z(n)}{n^s}
  \qquad (\Re(s)>1).
$$

The paper is organized as follows. Section~\ref{sec:prelim} establishes the summation formulas and Hecke relations used below. Sections~\ref{sec:first}, \ref{sec:pure}, and~\ref{sec:second} evaluate $\mathbb E_K[L\mathcal M^2]$, $\mathbb E_K[\mathcal M^2]$, and $\mathbb E_K[L^2\mathcal M^4]$, respectively. In Section~\ref{sec:positivity} we combine these estimates and choose the mollifier to prove Theorem~\ref{thm2}. 
\newline

\textbf{Acknowledgments:} AF was supported by the National Science Foundation (NSF CAREER grant DMS-2339274). MBM was supported in part by NSF grant DMS-2401461.

\medskip

\textbf{AI Disclosure:} The authors used ChatGPT-6 Astra and Claude Fable 5.2 to help with the numerical calculations in Section \ref{choice} and to proofread the paper. All of the mathematical ideas are due to the authors.

\section{Preliminaries}
\label{sec:prelim}

\begin{lemma}
 \label{lemma:EulerMacCross} 
Let $0<z<1$ and $\sigma>0$. Suppose $2\leq y_1 \leq y_2$, $\gamma\ll (\log y_2)^{-1}$ and that $f_1,f_2$ are continuous on $[0,1]$ and continuously differentiable on $(0,1]$, with $f_j(v)\ll1$ and $f_j'(v)\ll v^{\sigma-1}$ for $0<v\leq1$ and $j=1,2$. We have
\begin{align*}
& \sum_{n \leq y_1} \frac{d_z(n)}{n^{1+\gamma}} f_1\Big(\frac{\log y_1/n}{\log y_1} \Big)f_2\Big(\frac{\log y_2/n}{\log y_2}\Big) 
\\
&\qquad
= \frac{(\log y_1)^z}{\Gamma(z)} \int_0^{1}y_1^{-\gamma t}t^{z-1} f_1(1-t)f_2\Big(1-\frac{t \log y_1}{\log{y_2}}\Big) dt + O\big((\log y_1)^{z-1}\big),
\end{align*}
where the implied constant depends only on $z$, $\sigma$ and the choice of $f_j$.
\end{lemma}
\begin{proof}
From Theorem 1 of \cite{S}, we have
\begin{equation*}
\sum_{n\leq y}d_{z}(n)=\frac{y(\log y)^{z-1}}{\Gamma(z)}+O\big(y(\log y)^{z-2}\big)
\end{equation*}
for $y\geq2$. Since $z<1$, the integral $\int_2^\infty(\log x)^{z-2}x^{-1}\,dx$ converges, and so partial summation gives
\begin{equation}\label{dzsum}
\sum_{n\leq x}\frac{d_z(n)}{n}=\frac{(\log x)^z}{\Gamma(z+1)}+C_z+O\big((\log x)^{z-1}\big)
\end{equation}
for $x\geq2$, where $C_z$ is a constant. We claim that $C_z=0$. For $\sigma>0$, we have
\[
\zeta(1+\sigma)^z=\sum_{n\geq1}\frac{d_z(n)}{n^{1+\sigma}}=\sigma \int_1^\infty\bigg(\sum_{n\leq x}\frac{d_z(n)}{n}\bigg)\frac{dx}{x^{1+\sigma}}=\sigma^{-z}+C_z+O\big(\sigma^{1-z}\big)
\]
as $\sigma\to0^+$, by \eqref{dzsum}. On the other hand, $\zeta(1+\sigma)=\sigma^{-1}+O(1)$, so $\zeta(1+\sigma)^z=\sigma^{-z}+O(\sigma^{1-z})$. Since $z<1$, letting $\sigma\to0^+$ shows that $C_z=0$.

The lemma now follows from \eqref{dzsum} by partial summation. To bound the contribution of the error term in \eqref{dzsum}, we split the integral at $\sqrt{y_1}$. For $x\leq\sqrt{y_1}$, the arguments of $f_1'$ and $f_2'$ lie in $[\frac12,1]$, where $f_1',f_2'\ll1$. For $\sqrt{y_1}<x\leq y_1$, we use $(\log x)^{z-1}\ll(\log y_1)^{z-1}$ and $\int_0^1|f_j'(v)|\,dv\ll1$.
\end{proof}

We also have the following.

\begin{lemma}\label{EM2}
Let $0<z<1$ and $\sigma>0$. Suppose $y\geq2$, $\gamma_j\ll(\log y)^{-1}$ for $1\leq j\leq 6$ and that $f_j$,
$1\leq j\leq 4$, are continuous on $[0,1]$ and continuously differentiable on $(0,1]$, with $f_j(v)\ll1$ and $f_j'(v)\ll v^{\sigma-1}$ for $0<v\leq1$. We have
\begin{align*}
   & \sum_{\substack{n_1n_2n_3,n_1n_4n_5\leq y\\
                     n_2n_4n_6,n_3n_5n_6\leq y}}
     \frac{\prod_{j=1}^{6}d_z(n_j)}{\prod_{j=1}^{6}n_j^{1+\gamma_j}}
     f_1\Big(\frac{\log y/(n_1n_2n_3)}{\log y}\Big)
     f_2\Big(\frac{\log y/(n_1n_4n_5)}{\log y}\Big)
     f_3\Big(\frac{\log y/(n_2n_4n_6)}{\log y}\Big)\\
   &\qquad\times f_4\Big(\frac{\log y/(n_3n_5n_6)}{\log y}\Big)
     =\frac{(\log y)^{6z}}{\Gamma(z)^6}
     \idotsint\limits_{\substack{
       t_j\geq 0\\
       t_1+t_2+t_3\leq 1\\
       t_1+t_4+t_5\leq 1\\
       t_2+t_4+t_6\leq 1\\
       t_3+t_5+t_6\leq 1}}
     y^{-\sum_{j=1}^{6}\gamma_j t_j}
     \bigg(\prod_{j=1}^{6}t_j\bigg)^{z-1}
     f_1(1-t_1-t_2-t_3)\\
   &\qquad\quad\times f_2(1-t_1-t_4-t_5)
     f_3(1-t_2-t_4-t_6)f_4(1-t_3-t_5-t_6)
     \prod_{j=1}^{6}dt_j+O\big((\log y)^{6z-1}\big),
\end{align*}
where the implied constant depends only on $z$, $\sigma$ and the choice of $f_j$.
\end{lemma}

\begin{proof}
Using Lemma \ref{lemma:EulerMacCross} and after rescaling the functions
$f_1, f_2$, we get that
\begin{align}\label{rewritten}
   &\sum_{n\leq\min\{e^{a_1},e^{a_2}\}}
    \frac{d_z(n)}{n^{1+\gamma}}
    f_1\Big(\frac{a_1-\log n}{\log y}\Big)
    f_2\Big(\frac{a_2-\log n}{\log y}\Big)\\
   &\qquad=\frac{1}{\Gamma(z)}
    \int_0^{\min\{a_1,a_2\}} e^{-\gamma u}u^{z-1}
    f_1\Big(\frac{a_1-u}{\log y}\Big)
    f_2\Big(\frac{a_2-u}{\log y}\Big)\,du
    +O\Big(\big(1+\min\{a_1,a_2\}\big)^{z-1}\Big).\nonumber
\end{align}
Summing over $n_1$ and using equation \eqref{rewritten} above, we get that
\begin{align}
   &\sum_{n_1\leq\min\{\frac{y}{n_2n_3},\frac{y}{n_4n_5}\}}
    \frac{d_z(n_1)}{n_1^{1+\gamma_1}}
    f_1\Big(\frac{\log\frac{y}{n_2n_3}-\log n_1}{\log y}\Big)
    f_2\Big(\frac{\log\frac{y}{n_4n_5}-\log n_1}{\log y}\Big)
    \nonumber\\
   &\qquad=\frac{1}{\Gamma(z)}
    \int_0^{\min\{\log\frac{y}{n_2n_3},\log\frac{y}{n_4n_5}\}}
    e^{-\gamma_1 u_1}u_1^{z-1}
    f_1\Big(\frac{\log\frac{y}{n_2n_3}-u_1}{\log y}\Big)
    f_2\Big(\frac{\log\frac{y}{n_4n_5}-u_1}{\log y}\Big)\,du_1
    \nonumber\\
   &\qquad\qquad
    +O\bigg(\Big(1+\min\Big\{\log\frac{y}{n_2n_3},
                              \log\frac{y}{n_4n_5}\Big\}\Big)^{z-1}\bigg).
    \label{sumn1}
\end{align}
Introducing the sum over $n_2$ and focusing on the part coming from the
main term, we have that
\begin{align}
   &\sum_{n_2\leq\min\{\frac{y}{n_4n_6},\frac{y}{n_3e^{u_1}}\}}
    \frac{d_z(n_2)}{n_2^{1+\gamma_2}}
    f_1\Big(\frac{\log\frac{y}{n_2n_3}-u_1}{\log y}\Big)
    f_3\Big(\frac{\log\frac{y}{n_4n_6}-\log n_2}{\log y}\Big)
    \nonumber\\
   &\qquad=\frac{1}{\Gamma(z)}
    \int_0^{\min\{\log\frac{y}{n_3}-u_1,\log\frac{y}{n_4n_6}\}}
   e^{-\gamma_2 u_2} u_2^{z-1}
    f_1\Big(\frac{\log\frac{y}{n_3}-u_1-u_2}{\log y}\Big)
    f_3\Big(\frac{\log\frac{y}{n_4n_6}-u_2}{\log y}\Big)\,du_2
    \nonumber\\
   &\qquad\qquad
    +O\bigg(\Big(1+\min\Big\{\log\frac{y}{n_3}-u_1,
                              \log\frac{y}{n_4n_6}\Big\}\Big)^{z-1}\bigg).
    \label{n2}
\end{align}
We repeatedly sum over $n_3,\ldots,n_6$ and after a change of variables
$u_i\mapsto(\log y)t_i$, we obtain the main term in the lemma.

Now we focus on the error terms obtained from the above sums. The factors
$n_j^{-\gamma_j}$ and $e^{-\gamma_j u_j}$ are uniformly bounded since
$\log n_j,u_j\leq\log y$. The first error term, denoted by $E_1$, comes
from the sum over $n_1$ in equation \eqref{sumn1}. Writing
\begin{align*}
    \Big(1+\min\Big\{\log\frac{y}{n_2n_3},
                     \log\frac{y}{n_4n_5}\Big\}\Big)^{z-1}
    \ll \Big(1+\log\frac{y}{n_2n_3}\Big)^{z-1}
       +\Big(1+\log\frac{y}{n_4n_5}\Big)^{z-1}
\end{align*}
and introducing the sums over $n_2,\ldots,n_6$, we get that
\begin{align*}
    E_1\ll
    \sum_{\substack{n_2n_3\leq y,\,n_4n_5\leq y\\
                    n_2n_4n_6,\,n_3n_5n_6\leq y}}
    \frac{\prod_{j=2}^6 d_z(n_j)}{\prod_{j=2}^6 n_j}
    \bigg(\Big(1+\log\frac{y}{n_2n_3}\Big)^{z-1}
         +\Big(1+\log\frac{y}{n_4n_5}\Big)^{z-1}\bigg).
\end{align*}

We focus on the first term above; bounding the second one is similar.
We get that
\begin{align*}
    E_1\ll
    \bigg(\sum_{n\leq y}\frac{d_z(n)}{n}\bigg)^3
    \sum_{n_2n_3\leq y}\frac{d_z(n_2)d_z(n_3)}{n_2n_3}
    \Big(1+\log\frac{y}{n_2n_3}\Big)^{z-1}.
\end{align*}
We have
\begin{equation}\label{easysum}
    \bigg(\sum_{n\leq y}\frac{d_z(n)}{n}\bigg)^3
    \ll(\log y)^{3z},
\end{equation}
and
\begin{align*}
    \sum_{n_2n_3\leq y}\frac{d_z(n_2)d_z(n_3)}{n_2n_3}
    \Big(1+\log\frac{y}{n_2n_3}\Big)^{z-1}
    \leq\sum_{n\leq y}\frac{d_{2z}(n)}{n}
    \Big(1+\log\frac{y}{n}\Big)^{z-1}
    \ll(\log y)^{3z-1}.
\end{align*}
Combining the two bounds above shows that
\[
    E_1\ll(\log y)^{6z-1}.
\]

For the error term coming from the sum over $n_2$, we have that
\begin{align*}
    E_2&\ll
    \sum_{\substack{n_4n_5\leq y,\,n_4n_6\leq y\\
                    n_3n_5n_6\leq y}}
    \frac{\prod_{j=3}^{6}d_z(n_j)}{\prod_{j=3}^{6}n_j}
    \int_0^{\min\{\log\frac{y}{n_3},\,\log\frac{y}{n_4n_5}\}}
    u_1^{z-1}\\
    &\qquad\times
    \Big((1+\log y-u_1-\log n_3)^{z-1}
        +\big(1+\log y-\log(n_4n_6)\big)^{z-1}\Big)\,du_1.
\end{align*}
We bound the error term coming from the first term above; the second is
similar. We have
\begin{align*}
    E_2\ll
    \bigg(\sum_{n\leq y}\frac{d_z(n)}{n}\bigg)^3
    \sum_{n_3\leq y}\frac{d_z(n_3)}{n_3}
    \int_0^{\log\frac{y}{n_3}}
    u_1^{z-1}(1+\log y-u_1-\log n_3)^{z-1}\,du_1.
\end{align*}
Note that
\[
    \int_0^{\log\frac{y}{n_3}}
    u_1^{z-1}(1+\log y-u_1-\log n_3)^{z-1}\,du_1
    \ll\Big(1+\log\frac{y}{n_3}\Big)^{2z-1}.
\]
We have
\[
    \sum_{n_3\leq y}\frac{d_z(n_3)}{n_3}
    \Big(1+\log\frac{y}{n_3}\Big)^{2z-1}
    \ll(\log y)^{3z-1},
\]
since \eqref{rewritten} with $\gamma=0$ and $f_1=f_2=1$ gives
$\sum_{k\leq\log n<k+1}d_z(n)/n\ll(1+k)^{z-1}$, and we split the
sum over $k$ at $(\log y)/2$.
Using \eqref{easysum} shows that $E_2\ll(\log y)^{6z-1}$.
Bounding the error terms coming from the sums over $n_3,\ldots,n_6$
is similar.
\end{proof}

\begin{lemma}\label{lem:hecke1}
There exists a unique arithmetic function $c_r(m,n)$ for $r|mn$, independent of the eigenform, such that for every $k$ and every $f \in H_{2k}$ and all $m,n\in\mathbb{N}$ we have
\begin{equation}\label{toprove}
\mu_{1/2,f}(m)\mu_{1/2,f}(n)=\sum_{r\mid mn}c_r(m,n)\,\lambda_f(r^2). 
\end{equation} 
The function $c_r(n_1,n_2)$ is multiplicative, i.e., 
\[
c_r(m_1,m_2) \, c_s(n_1,n_2)=c_{rs}(m_1n_1,m_2n_2)
\]
if $(m_1m_2,n_1n_2)=1$, $r |m_1 m_2$, $s|n_1n_2$. In addition, we have $$|c_r(m,n)|\le d_3(m) \, d_3(n).$$
\end{lemma}
\begin{proof}
    We will first prove the following. Let \(\cD\) be a finite set of positive integers, and suppose constants \(A_d\), independent of \(f\) and its weight, satisfy
\begin{equation}
\label{indep}
\sum_{d\in \cD}A_d\lambda_f(d^2)=0
\end{equation}
for every normalized level-one holomorphic Hecke eigenform \(f\), allowing all even weights. Then $A_d=0$ for every $d \in \cD$.

For fixed \(d,e\), Petersson orthogonality gives
\begin{equation}
\sumh_{f\in H_{2k}}\lambda_f(d^2)\lambda_f(e^2)
=\delta_{d,e}+o(1),
\label{petterson}
\end{equation}
as $k \to \infty$.
Fix \(e\in \cD\). Multiplying \eqref{indep} by \(\lambda_f(e^2)\) and taking the harmonic sum gives
\[
\begin{aligned}
0
&=\sum_{d\in \cD}A_d
  \sumh_{f\in H_{2k}}\lambda_f(d^2)\lambda_f(e^2)=\sum_{d\in \cD}A_d\bigl(\delta_{d,e}+o(1)\bigr)
=A_e+o(1).
\end{aligned}
\]
Letting \(k\to\infty\), we obtain \(A_e=0\). Thus, the functions
\[
f\longmapsto\lambda_f(d^2)
\]
are linearly independent on the family of eigenforms of all even weights.

We now construct the coefficients in \eqref{toprove}. We have
\[
\sum_{a\ge0}\mu_{1/2,f}(p^a)T^a
=
\bigl(1-\lambda_f(p^2)T+\lambda_f(p^2)T^2-T^3\bigr)^{1/2}.
\]
Taking the coefficient of \(T^a\) in the binomial expansion yields
\begin{equation}
\label{muf}
\mu_{1/2,f}(p^a)
=
\sum_{i=0}^{a}\binom{1/2}{i}
[T^a]\bigl(-\lambda_f(p^2)T+\lambda_f(p^2)T^2-T^3\bigr)^i.
\end{equation}
Terms with \(i>a\) cannot contribute because they are divisible by \(T^i\), and hence by $T^{a+1}$.
From \eqref{muf} we obtain
\begin{equation}
\mu_{1/2,f}(p^a)=\sum_{i=0}^{a}b_{a,i}\lambda_f(p^2)^i,
\label{mufpa}
\end{equation}
where the rational numbers \(b_{a,i}\) depend only on \(a,i\).

Next, the Hecke relations imply that there are integers \(A_{h,j}\), independent of \(f\), such that
\begin{equation}
\lambda_f(p^2)^h
=\sum_{j=0}^{h}A_{h,j}\lambda_f(p^{2j}).
\label{heckepol}
\end{equation}
Combining \eqref{mufpa} and \eqref{heckepol}, we therefore have
\begin{equation}
\label{mufpapb}
\mu_{1/2,f}(p^a)\mu_{1/2,f}(p^b)
=
\sum_{\ell=0}^{a+b}
c_{p^\ell}(p^a,p^b)\lambda_f(p^{2\ell}),
\end{equation}
where explicitly
\[
c_{p^\ell}(p^a,p^b)
=
\sum_{i=0}^{a}\sum_{j=0}^{b}
b_{a,i}b_{b,j}A_{i+j,\ell},
\]
with \(A_{h,\ell}=0\) for \(\ell>h\). These coefficients are rational and independent of \(f\) and its weight.

Now let \(S\) be the set of primes dividing \(mn\), and write
\(m=\prod_{p\in S}p^{a_p}\) and \(n=\prod_{p\in S}p^{b_p}\).
By multiplicativity of \(\mu_{1/2,f}\) and from \eqref{mufpapb},
\[
\begin{aligned}
\mu_{1/2,f}(m)\mu_{1/2,f}(n)
&=\prod_{p\in S}\mu_{1/2,f}(p^{a_p})\mu_{1/2,f}(p^{b_p})=\prod_{p\in S}
\bigg(
\sum_{\ell=0}^{a_p+b_p}
c_{p^\ell}(p^{a_p},p^{b_p})\lambda_f(p^{2\ell})
\bigg).
\end{aligned}
\]

Expanding this product and using the multiplicativity of the Hecke eigenvalues gives
\[
\mu_{1/2,f}(m)\mu_{1/2,f}(n)
=
\sum_{d\mid mn}
\bigg(
\prod_{p\in S}
c_{p^{v_p(d)}}(p^{a_p},p^{b_p})
\bigg)\lambda_f(d^2).
\]
We define \(c_d(m,n)\) to be the expression in parentheses above. This gives \eqref{toprove}. Uniqueness follows from the linear independence proved above.

To bound $c_r(m,n)$, we multiply \eqref{toprove} by $\lambda_f(r^2)$ and take the harmonic sum over $H_{2k}$. By \eqref{petterson}, the right hand side tends to $c_r(m,n)$ as $k\to\infty$. By the Cauchy--Schwarz inequality and \eqref{petterson}, $\sum_{f\in H_{2k}}^h|\lambda_f(r^2)|\leq1+o(1)$. The bound $|\mu_{1/2,f}(n)|\leq d_3(n)$ then gives $|c_r(m,n)|\leq d_3(m)d_3(n)$.

The multiplicativity follows from the definition of $c_d(m,n)$. If $(m_1m_2,n_1n_2)=1$, $r| m_1m_2$ and $s| n_1n_2$, then
\begin{align*}
c_{rs}(m_1n_1,m_2n_2)&=\prod_{p\mid m_1m_2}c_{p^{v_p(r)}}\big(p^{v_p(m_1)},p^{v_p(m_2)}\big)\prod_{p\mid n_1n_2}c_{p^{v_p(s)}}\big(p^{v_p(n_1)},p^{v_p(n_2)}\big)\\
&=c_r(m_1,m_2)\,c_s(n_1,n_2).
\end{align*}
This finishes the proof.
\kommentar{{\color{blue} (Micah: Claude suggests replacing this blue passage by the red passage above)
It remains to prove the multiplicativity property. Put
$
M=m_1m_2, N=n_1n_2,(M,N)=1.
$
The multiplicativity of \(\mu_{1/2,f}\) gives
\[
\mu_{1/2,f}(m_1n_1)\mu_{1/2,f}(m_2n_2)
=
\mu_{1/2,f}(m_1)\mu_{1/2,f}(m_2)\mu_{1/2,f}(n_1)\mu_{1/2,f}(n_2).
\]
Applying \eqref{toprove} to both sides gives
\begin{align}
\label{id}
\sum_{d\mid MN}c_d(m_1n_1,m_2n_2)\lambda_f(d^2)
&=
\sum_{u\mid M}\sum_{v\mid N}
c_u(m_1,m_2)c_v(n_1,n_2)
\lambda_f(u^2)\lambda_f(v^2)\nonumber\\
&=
\sum_{u\mid M}\sum_{v\mid N}
c_u(m_1,m_2)c_v(n_1,n_2)
\lambda_f((uv)^2), 
\end{align}
where we used the fact that \((u,v)=1\).

Since \((M,N)=1\), every divisor \(d\mid MN\) has a unique representation
$
d=uv, u\mid M, v\mid N,
$
namely
$
u=\gcd(d,M), v=\gcd(d,N).
$
Consequently, \eqref{id} becomes
\[
\sum_{d\mid MN}
\left(
c_d(m_1n_1,m_2n_2)
-c_{\gcd(d,M)}(m_1,m_2)c_{\gcd(d,N)}(n_1,n_2)
\right)\lambda_f(d^2)=0.
\]
Since the above holds for every $f$ of even weight, using the independence statement we proved before shows that every bracket above is zero.

Finally, take \(d=rs\). Since \(r| M\), \(s| N\) and \((M,N)=1\),
$
\gcd(rs,M)=r$ and $\gcd(rs,N)=s.
$
This finishes the proof.}}
\end{proof}

By \eqref{mobiussymmetric} and using the lemma above, we have 
\begin{align}\label{formulac}
    c_{p^r}(p,1)=
 \begin{cases}
0 & \text{if }r=0,\\
-\frac12 &  \text{if }r=1,
    \end{cases}
    \qquad c_{1}(p^{2},1)=-\frac18,
    \qquad c_1(p,p)=\frac14.
\end{align}

\section{Evaluating $\mathbb E_K[L\mathcal M^2]$}
\label{sec:first}
In this section, we shall prove the following result.

\begin{proposition}\label{mainprop1}
For every 
\begin{equation}\label{formulaeta}
0<\xi_1<\frac12\min\Big\{1,\min J-\frac58\Big\},
\end{equation}
we have
\begin{equation}\label{defcalS1}
 \mathbb E_K[L\mathcal M^2]
 = A+O(K^{-1+4\vartheta+\varepsilon})
    +O\big((\log K)^{-\xi_1}\big),
\end{equation}
where
    \begin{align*}
       A&=\frac{2^{1/4}}{2\vartheta\Gamma(\frac14)\Gamma(\frac38)^2}\int_0^1\int_{0}^{1-t}\int_{0}^{1-t}t^{-3/4}P'(x_1)P'(x_2)(1-t-x_1)^{-5/8}(1-t-x_2)^{-5/8}dx_1dx_2dt\\
        &+\frac{2^{1/4}}{\Gamma(\frac14)\Gamma(\frac38)\Gamma(\frac{11}{8})}\int_0^1\int_{0}^{1-t}\int_{0}^{1-t}t^{-3/4}P'(x_1)P'(x_2)(1-t-x_1)^{-5/8}(1-t-x_2)^{3/8}dx_1dx_2dt.
    \end{align*}
\end{proposition}

We first need the following twisted first moment for symmetric square $L$--functions, which is Theorem 2.1 in \cite{Kh}.

\begin{lemma}\label{symmetric1}
   Uniformly for $r\ll K^{2-\varepsilon}$ we have
   \begin{equation} \label{formulasymmetric1}
\mathbb E_K[L\lambda_f(r^2)]
=\frac{1}{\sqrt r}\Big(\log\frac{K}{r}
  +C_1\Big)
+O_\varepsilon\big(K^{-1+\varepsilon}\sqrt r\big),
\end{equation}
    where
    \[
C_1=\frac{1}{\widetilde{\Phi}(1)}\int_0^\infty\Phi(u)\log(2u)du+C_2
\]
    for some absolute constant $C_2$.
\end{lemma}

Expanding $\mathcal{M}(\tfrac12,\sym f)^2$ in \eqref{defcalS1} and using Lemma~\ref{lem:hecke1} we get
\[
\mathbb E_K[L\mathcal M^2]=\sum_{n_1,n_2\le y}\frac{P_{n_1}P_{n_2}}{\sqrt{n_1n_2}}\sum_{r\mid n_1n_2}c_r(n_1,n_2)\mathbb E_K[L\lambda_f(r^2)].
\]
We next apply Lemma \ref{symmetric1}. By the bound on $c_r(n_1,n_2)$ in Lemma \ref{lem:hecke1}, the contribution of the $O$-term in \eqref{formulasymmetric1} is $O_\varepsilon(K^{-1+\varepsilon} y^2)$. 
Hence
\begin{align*}
\mathbb E_K[L\mathcal M^2]
&=\sum_{n_1,n_2\le y}\frac{P_{n_1}P_{n_2}}{\sqrt{n_1n_2}}
\sum_{r\mid n_1n_2}\frac{c_r(n_1,n_2)}{\sqrt{r}}
\Big(\log\frac{K}{r}+C_1\Big)+O_\varepsilon(K^{-1+4\vartheta+\varepsilon}).
\end{align*}

Note that \begin{equation}\label{gammaform}
\frac{1}{2\pi i}\int_{(c)}x^u\frac{du}{u^{z}}=\frac{(\log x)^{z-1}}{\Gamma(z)}
\end{equation}
for $c>0$, $x\geq 1$ and $\Re(z)>1$, and the integral is $0$ for $0<x<1$  \cite[(3.381.4)]{GR}. 
So
\begin{equation}\label{Pform}
P_n=\sum_{j\in J}\frac{a_j\Gamma(j+1)}{(\log y)^j}\frac{1}{2\pi i}\int_{(2)}\Big(\frac{y}{n}\Big)^u\frac{du}{u^{j+1}}.
\end{equation}
We hence obtain that
\begin{align*}
\mathbb E_K[L\mathcal M^2]&=\sum_{j_1,j_2\in J}\frac{a_{j_1}a_{j_2}\Gamma(j_1+1)\Gamma(j_2+1)}{(\log y)^{j_1+j_2}}\frac{1}{(2\pi i)^2}\int_{(2)}\int_{(2)}y^{u_1+u_2}\sum_{n_1,n_2}\frac{1}{n_1^{1/2+u_1}n_2^{1/2+u_2}}\\
&\qquad\times\sum_{r\mid n_1n_2}\frac{c_r(n_1,n_2)}{\sqrt{r}}\Big(\log\frac{K}{r}+C_1\Big)\frac{du_1du_2}{u_1^{j_1+1}u_2^{j_2+1}}+O_\varepsilon(K^{-1+4\vartheta+\varepsilon}).
\end{align*}

We need the following result.

\begin{lemma}\label{lemmaD1}
Let
\begin{align}\label{formulaD1}
D_1(s)&=K^s\sum_{j_1,j_2\in J}\frac{a_{j_1}a_{j_2}\Gamma(j_1+1)\Gamma(j_2+1)}{(\log y)^{j_1+j_2}}\frac{1}{(2\pi i)^2}\int_{(2)}\int_{(2)}y^{u_1+u_2}\sum_{n_1,n_2}\frac{1}{n_1^{1/2+u_1}n_2^{1/2+u_2}}\\
&\qquad\times\sum_{r\mid n_1n_2}\frac{c_r(n_1,n_2)}{r^{1/2+s}}\frac{du_1du_2}{u_1^{j_1+1}u_2^{j_2+1}}.\nonumber
\end{align}
Then for every $\xi_1$ satisfying \eqref{formulaeta}, we have
\begin{align*}
       & D_1(s)=\frac{2^{1/4}K^s}{\Gamma(\frac14)(\log y)}\sum_{\ell_1,\ell_2\geq 0}\binom{1/2}{\ell_1}\binom{1/2}{\ell_2}\frac{(s\log y)^{\ell_1+\ell_2}}{\Gamma(\ell_1+3/8)\Gamma(\ell_2+3/8)}\\
        &\qquad\times \int_0^1\int_{0}^{1-t}\int_{0}^{1-t}t^{-3/4}P'(x_1)P'(x_2)(1-t-x_1)^{\ell_1-5/8}(1-t-x_2)^{\ell_2-5/8}dx_1dx_2dt\\
        &\qquad+O\big((\log K)^{-1-\xi_1}\big),
    \end{align*}
uniformly for $s\ll (\log K)^{-1}$.
\end{lemma}
\begin{proof}
By the maximum modulus principle, it suffices to prove the lemma for $|s|\asymp(\log K)^{-1}$.

Since $c_r(n_1,n_2)$ is multiplicative by Lemma~\ref{lem:hecke1}, the sum over $n_1,n_2$ in \eqref{formulaD1} is
\begin{align*}
\prod_{p}\sum_{\substack{n_1,n_2\geq 0\\0\leq r\leq n_1+n_2}}\frac{c_{p^r}(p^{n_1},p^{n_2})}{p^{n_1(1/2+u_1)+n_2(1/2+u_2)+r(1/2+s)}}.
\end{align*}
In view of \eqref{formulac} this is
\begin{align*}
B_1(s;u_1,u_2)\frac{\zeta(1+u_1+u_2)^{1/4}}{\zeta(1+2u_1)^{1/8}\zeta(1+2u_2)^{1/8}\zeta(1+s+u_1)^{1/2}\zeta(1+s+u_2)^{1/2}},
\end{align*}
for some arithmetic factor $B_1(s;u_1,u_2)$ converging absolutely in a product of half-planes containing the origin.

We
move both contours in \eqref{formulaD1} to $\Re(u_1)=\Re(u_2)=c/\log y$, with $c>2|s|\log y$
fixed. Since $B_1$ is bounded,
$|\zeta(1+u_1+u_2)|\ll\log y$, and $1/\zeta(1+w)\ll |w|$ for $\Re( w)>0$,
the integrand is
\begin{equation}\label{first-scaled-contours}
 \ll (\log y)^{1/4}\prod_{k=1}^2\frac{|u_k|^{5/8-j_k-1}}{(\log y)^{j_k}},
\end{equation}
and this gives \(D_1(s)\ll(\log y)^{-1}\).

First consider the region \(\max\{|\Im (u_1)|,|\Im (u_2)|\}>(\log y)^{-1/2}\). Using \eqref{first-scaled-contours} again and integrating shows that the contribution of this region is 
$
O\big((\log y)^{-1-(\min J-5/8)/2}\big).
$

We next restrict to the region where $\max\{|\Im (u_1)|,|\Im (u_2)|\}\leq (\log y)^{-1/2}$. Here Taylor’s formula gives
\[
B_1(s;u_1,u_2)
=B_1(0;0,0)+O\big(|s|+|u_1|+|u_2|\big)
=B_1(0;0,0)+O\big((\log y)^{-1/2}\big).
\]
Hence, replacing \(B_1(s;u_1,u_2)\) by \(B_1(0;0,0)\) in this region and using the above bound, together with the fact that $D_1(s) \ll (\log y)^{-1}$ gives an error of \(O((\log y)^{-3/2})\).

With \(B_1(0;0,0)\) in the integrand, the same tail estimate from before allows us to extend both integrals back to the full lines \(\Re (u_1)=\Re (u_2)=c/\log y\). This introduces an error of \(O((\log y)^{-1-(\min J-5/8)/2})\). Hence overall, we get an error of size \(O((\log y)^{-1-\xi_1})\).

We shall verify in Section \ref{arithmrticalfactor1}
below that $B_1(0;0,0) = 1$, a result we now use freely.
Writing $\zeta(1+u_1+u_2)^{1/4}$ in its Dirichlet series and reversing the order of the sum and integral, we get
\begin{align*}
&D_1(s)=K^s\sum_{n\leq y}\frac{d_{1/4}(n)}{n}\sum_{j_1,j_2\in J}\frac{a_{j_1}a_{j_2}\Gamma(j_1+1)\Gamma(j_2+1)}{(\log y)^{j_1+j_2}}\frac{1}{(2\pi i)^2}\int_{(c/\log y)}\int_{(c/\log y)}\Big(\frac{y}{n}\Big)^{u_1+u_2}\\
&\quad\times \frac{1}{\zeta(1+2u_1)^{1/8}\zeta(1+2u_2)^{1/8}\zeta(1+s+u_1)^{1/2}\zeta(1+s+u_2)^{1/2}}\frac{du_1du_2}{u_1^{j_1+1}u_2^{j_2+1}} +O \big((\log y)^{-1-\xi_1}\big),
\end{align*}
where the summation over $n$ has been truncated to $n\leq y$, otherwise we can move the contours far to the right.
  The variables $u_1,u_2$ in $D_1(s)$ are now separated so we obtain that
\begin{align*}
D_1(s)=K^s\sum_{n\leq y}\frac{d_{1/4}(n)}{n}T_1(s;n)^2+O\big((\log K)^{-1-\xi_1}\big),
\end{align*}
where
\begin{equation*}
T_1(s;n)=\sum_{j\in J}\frac{a_j\Gamma(j+1)}{(\log y)^{j}}\frac{1}{2\pi i}\int_{(c/\log y)}\Big(\frac{y}{n}\Big)^u\frac{1}{\zeta(1+2u)^{1/8}\zeta(1+s+u)^{1/2}}\frac{du}{u^{j+1}}.
\end{equation*} 

For $|\Im( u)| \leq (\log y)^{-1/2}$, we have
\[
\zeta(1+2u)^{-1/8}=(2u)^{1/8}\big(1+O(|u|)\big),
\]
and
\[
\zeta(1+s+u)^{-1/2}=(s+u)^{1/2}\big(1+O(|s|+|u|)\big).
\]
Similarly as before, the error term in $T_1(s;n)$ is $O((\log y)^{-5/8-\xi_1})$, and the contribution of the $O$-terms to $D_1(s)$ is  $\ll (\log K)^{-1-\xi_1}$. We then get
\begin{align*}
T_1(s;n)&=2^{1/8}\sum_{j\in J}\frac{a_j\Gamma(j+1)}{(\log y)^{j}}\frac{1}{2\pi i}\int_{(c/\log y)}\Big(\frac{y}{n}\Big)^u(s+u)^{1/2}\frac{du}{u^{j+7/8}} + O \big((\log y)^{-5/8-\xi_1}\big)\\
&=2^{1/8}\sum_{\ell\geq 0}\binom{1/2}{\ell}s^\ell\sum_{j\in J}\frac{a_j\Gamma(j+1)}{(\log y)^{j}}\frac{1}{2\pi i}\int_{(c/\log y)}\Big(\frac{y}{n}\Big)^u\frac{du}{u^{\ell+j+3/8}} + O \big((\log y)^{-5/8-\xi_1}\big).
\end{align*}
From \eqref{gammaform} we obtain that
\begin{align*}
T_1(s;n)&=2^{1/8}\sum_{\ell\geq 0}\binom{1/2}{\ell}s^\ell\sum_{j\in J}\frac{a_j\Gamma(j+1)}{(\log y)^{j}}\frac{(\log y/n)^{\ell+j-5/8}}{\Gamma(\ell+j+3/8)}+ O \big((\log y)^{-5/8-\xi_1}\big).
\end{align*}

Note that
\begin{equation}\label{beta}
\int_0^x t^{a-1}(x-t)^{b-1}dt=\frac{\Gamma(a)\Gamma(b)}{\Gamma(a+b)}x^{a+b-1}
\end{equation}
for $\Re(a),\Re(b)>0$ \cite[(3.191.1)]{GR}. With $a=j$ and $b=\ell+3/8$, we deduce from \eqref{beta} that
\begin{align*}
    \sum_{j\in J}\frac{a_j\Gamma(j+1)}{(\log y)^{j}}\frac{(\log y/n)^{\ell+j-5/8}}{\Gamma(\ell+j+3/8)}&=\frac{1}{\Gamma(\ell+3/8)}\sum_{j\in J}\frac{ja_j}{(\log y)^{j}}\int_{0}^{\log\frac{y}{n}}t^{j-1}\Big(\log\frac{y}{n}-t\Big)^{\ell-5/8}dt\\
    &=\frac{(\log y)^{\ell-5/8}}{\Gamma(\ell+3/8)}\int_{0}^{\frac{\log y/n}{\log y}}P'(x)\Big(\frac{\log y/n}{\log y}-x\Big)^{\ell-5/8}dx,
\end{align*}
where we used the change of variables $t\rightarrow x\log y$. So
\begin{align*}
T_1(s;n)&=\frac{2^{1/8}}{(\log y)^{5/8}}\sum_{\ell\geq 0}\binom{1/2}{\ell}\frac{(s\log y)^{\ell}}{\Gamma(\ell+3/8)}\int_{0}^{\frac{\log y/n}{\log y}}P'(x)\Big(\frac{\log y/n}{\log y}-x\Big)^{\ell-5/8}dx\\
&\qquad+ O \big((\log y)^{-5/8-\xi_1}\big),
\end{align*}
and it follows that
\begin{align*}
   D_1(s) &=\frac{2^{1/4}K^s}{(\log y)^{5/4}}\sum_{\ell_1,\ell_2\geq 0}\binom{1/2}{\ell_1}\binom{1/2}{\ell_2}\frac{(s\log y)^{\ell_1+\ell_2}}{\Gamma(\ell_1+3/8)\Gamma(\ell_2+3/8)}\\
     &\qquad \times\sum_{n\leq y}\frac{d_{1/4}(n)}{n}\int_{0}^{\frac{\log y/n}{\log y}}\int_{0}^{\frac{\log y/n}{\log y}}P'(x_1)P'(x_2)\\
     &\qquad\qquad\times\Big(\frac{\log y/n}{\log y}-x_1\Big)^{\ell_1-5/8}\Big(\frac{\log y/n}{\log y}-x_2\Big)^{\ell_2-5/8}dx_1dx_2+O\big((\log K)^{-1-\xi_1}\big).
\end{align*}
Applying Lemma \ref{lemma:EulerMacCross} we obtain the result.
\end{proof}

Going back to $\mathbb E_K[L\mathcal M^2]$, we have
\begin{equation*}
\mathbb E_K[L\mathcal M^2]
= D_1'(0)+C_1D_1(0)
+O_\varepsilon(K^{-1+4\vartheta+\varepsilon}).
\end{equation*}
Since Lemma \ref{lemmaD1} holds uniformly for $s\ll(\log K)^{-1}$, the term $D_1'(0)$ can
be obtained as an integral of radius $\asymp (\log K)^{-1}$ around the point $s=0$.
Proposition \ref{mainprop1} now follows from Lemma \ref{lemmaD1}.

\subsection{The arithmetical factor}\label{arithmrticalfactor1}

Here we will prove that $B_1(0;0,0)=1$.

\begin{lemma}
We have that
$$B_1(s;s,s)=1.$$
    \end{lemma}
\begin{proof}
Let $$M_r(z) = \sum_{j=-r}^r z^j.$$ We have that 
 \begin{equation}
 \label{hr}
     \lambda_f(p^{2r}) = M_r(\alpha_p^2),
 \end{equation} where $\alpha_p, \alpha_p^{-1}$ are the Satake parameters of $f$. 
  
  By the definition of $\mu_{1/2,f}$,
  $$L(s, \text{sym}^2f)^{-1/2} = \prod_p \sum_{n \geq 0} \frac{\mu_{1/2,f}(p^n)}{p^{ns}}.$$
  Using the Euler product for $L(s, \text{sym}^2 f)$, we also have that
  $$ L(s,\text{sym}^2 f)^{-1/2} = \prod_p \Big(  1 - \frac{\alpha_p^2}{p^s}\Big)^{1/2} \Big(  1 - \frac{\alpha_p^{-2}}{p^s}\Big)^{1/2} \Big(  1 - \frac{1}{p^s}\Big)^{1/2}.$$
  Combining the two equations above, using Lemma \ref{lem:hecke1}, and writing $T=p^{-s}$ gives that
\begin{align*}
    \sum_{m,n \geq 0} \sum_{r=0}^{m+n} c_{p^r}(p^m,p^n) \lambda_f(p^{2r}) T^{m+n} = 1 - \lambda_f(p^2) T + \lambda_f(p^2) T^2 - T^3.
\end{align*}

Now recall equation \eqref{hr}. Replacing $\alpha_p^2 \rightarrow z$, for a new variable $z$, we have that
\begin{align*}
    \sum_{m,n \geq 0} \sum_{r=0}^{m+n} c_{p^r}(p^m,p^n) M_r(z) T^{m+n} = 1 - M_1(z) T + M_1(z) T^2 - T^3.
\end{align*}
Rearranging, we have that 
$$
\sum_{r\ge0}
\bigg(
\sum_{\substack{m,n\ge0\\m+n\ge r}}
c_{p^r}(p^m,p^n)T^{m+n}
\bigg)M_r(z)
=
(1-T^3)M_0(z)+(-T+T^2)M_1(z).
$$
By the linear independence of the $M_r(z)$,
\begin{equation}
\label{cpr}
\sum_{\substack{m,n\ge0\\m+n\ge r}}
c_{p^r}(p^m,p^n)T^{m+n}
=
\begin{cases}
1-T^3&r=0,\\
-T+T^2&r=1,\\
0&r\ge2.
\end{cases}
\end{equation}
 Multiplying the above by $T^r$ and summing over $r$ gives
$$ \sum_{\substack{m,n \geq 0 \\  0 \leq r \leq m+n }} c_{p^r}(p^m,p^n) T^{m+n+r} = 1-T^2. $$ Replacing $T$ by $p^{-1/2-s}$ finishes the proof.
\end{proof}

\section{Evaluating $\mathbb E_K[\mathcal M^2]$}
\label{sec:pure}
In this section we shall prove the following result.

\begin{proposition}\label{mainprop1'}
We have
\begin{equation}\label{defcalS1'}
 \mathbb E_K[\mathcal M^2]
 = B+O\big((\log K)^{-1}\big),
\end{equation}
where
\begin{align*}
B&=\frac{2^{1/4}}{\zeta(\frac32)\Gamma(\frac14)\Gamma(\frac78)^2}\int_{0}^{1}t^{-3/4}\bigg(\int_{0}^{1-t}P'(x)(1-t-x)^{-1/8}dx\bigg)^2dt.
\end{align*}
\end{proposition}

Using Lemma \ref{lem:hecke1}, it follows that
\begin{equation}\label{eq:sym-epsilon-hecke}
\mathbb E_K[\mathcal M^2]
=\sum_{m,n\leq y}\frac{P_mP_n}{\sqrt{mn}}
  \sum_{r\mid mn}c_r(m,n)\,\mathbb E_K[\lambda_f(r^2)].
\end{equation}
The Petersson trace formula gives
\[
\sumh_{f\in H_{2k}}\lambda_f(r^2)
=\mathbf{1}_{\{r=1\}}
 +2\pi(-1)^k\sum_{c\geq1}\frac{S(1,r^2;c)}{c}
 J_{2k-1}\Big(\frac{4\pi r}{c}\Big).
\]
Here $r\leq y^2=K^{4\vartheta}\leq K^{5/8}$, whereas the order
$2k-1$ of the Bessel function satisfies $2k-1 \asymp K$. Using
$|S(1,r^2;c)|\leq c$ and
\[
|J_{2k-1}(x)|\leq\frac{(x/2)^{2k-1}}{\Gamma(2k)}
\leq\Big(\frac{ex}{2(2k-1)}\Big)^{2k-1},
\]
(see, for example, \cite[p.70]{ILS}), we bound the sum over $c$ by
\[
\Big(\frac{2\pi e r}{2k-1}\Big)^{2k-1}
\sum_{c\geq1}c^{-2k+1}\ll K^{-D}
\]
for every $D>0$, where we used the fact that $r\leq K^{5/8}$. Taking $r=1$ gives
\[
W_K=\big(1+O(K^{-D})\big)\sum_k\Phi\Big(\frac kK\Big).
\]
Hence, after averaging over $k$,
\[
\mathbb E_K[\lambda_f(r^2)]
=\mathbf{1}_{\{r=1\}}+O(K^{-D}).
\]
Since from Lemma \ref{lem:hecke1} we have that $|c_r(m,n)|\leq d_3(m)d_3(n)$, we may take $D$ sufficiently
large that the total error in \eqref{eq:sym-epsilon-hecke} is $O(K^{-D})$.
It follows that
\begin{equation}\label{expm}
\mathbb E_K[\mathcal M^2]
=\sum_{m,n\leq y}\frac{c_1(m,n)P_mP_n}{\sqrt{mn}}+O(K^{-D}).
\end{equation}

Using equation \eqref{Pform}, we have that 
\begin{equation}\label{melin2}
\begin{aligned}
\sum_{m,n\leq y}\frac{c_1(m,n)P_mP_n}{\sqrt{mn}}
&=
\sum_{j_1,j_2 \in J}
\frac{a_{j_1}a_{j_2}\Gamma(j_1+1)\Gamma(j_2+1)}
     {(2\pi i)^2(\log y)^{j_1+j_2}}\\
&\quad\times
\int_{(2)}\int_{(2)}
\frac{y^{u_1+u_2}}{u_1^{j_1+1}u_2^{j_2+1}}
\sum_{m,n\geq1}
\frac{c_1(m,n)}{m^{1/2+u_1}n^{1/2+u_2}}
\,du_1\,du_2.
\end{aligned}
\end{equation}
From the multiplicativity of the coefficients $c_1(m,n)$ in Lemma \ref{lem:hecke1}, we get
\begin{align*}
 \sum_{m,n\geq1}
\frac{c_1(m,n)}{m^{1/2+u_1}n^{1/2+u_2}}
 =  \prod_p \sum_{a,b \geq 0} \frac{c_1(p^a,p^b)}{p^{a(1/2+u_1)} p^{b(1/2+u_2)}}  .
\end{align*}
By \eqref{formulac} and the fact that $c_r(m,n)=c_r(n,m)$ for $r|mn$, we have that the above is equal to 
\begin{align*}
\prod_p   &  
\sum_{a,b\geq0}
\frac{c_1(p^a,p^b)}{p^{a(1/2+u_1)+b(1/2+u_2)}}
= \prod_p \Big(
1-\frac{1}{8p^{1+2u_1}}-\frac{1}{8p^{1+2u_2}}
 +\frac{1}{4p^{1+u_1+u_2}}+O(p^{-3/2})\Big) \\
 &= B_1'(u_1,u_2)\,
\frac{\zeta(1+u_1+u_2)^{1/4}}
     {\zeta(1+2u_1)^{1/8}\zeta(1+2u_2)^{1/8}},
\end{align*}
for some arithmetic factor $B_1'(u_1,u_2)$ converging absolutely in a product of half-planes containing the origin. Note that from \eqref{cpr} with $r=0$ and $T=p^{-1/2}$, it follows that $B_1'(0,0)=1/\zeta(3/2)$.

We then get that
\begin{align*}
\mathbb E_K[\mathcal M^2]
&=\sum_{j_1,j_2\in J}
  \frac{a_{j_1}a_{j_2}\Gamma(j_1+1)\Gamma(j_2+1)}
       {(\log y)^{j_1+j_2}}\\
&\qquad\times\frac{1}{(2\pi i)^2}\int_{(2)}\int_{(2)}y^{u_1+u_2}
  \frac{B_1'(u_1,u_2)\zeta(1+u_1+u_2)^{1/4}}
       {\zeta(1+2u_1)^{1/8}\zeta(1+2u_2)^{1/8}}
  \frac{du_1 du_2}{u_1^{j_1+1}u_2^{j_2+1}}+O_D(K^{-D}).
\end{align*}
As before, we write $\zeta(1+u_1+u_2)^{1/4}$ in its Dirichlet series and reverse the order of the sum and integral to get
\begin{align*}
\mathbb E_K[\mathcal M^2]
&=\sum_{n\leq y}\frac{d_{1/4}(n)}{n}
  \sum_{j_1,j_2\in J}
  \frac{a_{j_1}a_{j_2}\Gamma(j_1+1)\Gamma(j_2+1)}
       {(\log y)^{j_1+j_2}}
  \frac{1}{(2\pi i)^2}\int_{(2)}\int_{(2)}
  \Big(\frac{y}{n}\Big)^{u_1+u_2}\\
&\qquad\times
  \frac{B_1'(u_1,u_2)}
       {\zeta(1+2u_1)^{1/8}\zeta(1+2u_2)^{1/8}}
  \frac{du_1du_2}{u_1^{j_1+1}u_2^{j_2+1}}+O_D(K^{-D}),
\end{align*}
where the summation over $n$ has been truncated to $n\leq y$.

We now move the contours to $\Re(u_1)=\Re(u_2)\asymp (\log K)^{-1}$. Bounding the integrals trivially shows that $\mathbb E_K[\mathcal M^2] \ll 1$. So, as before, we can replace $B_1'(u_1,u_2)$ by $B_1'(0,0)$ at the cost of an error of size $O((\log K)^{-1})$. Since $B_1'(0,0)=1/\zeta(3/2)$, and the variables $u_1,u_2$ are now separated we obtain that
\begin{align*}
\mathbb E_K[\mathcal M^2]
&=\frac{1}{\zeta(\frac32)}
  \sum_{n\leq y}\frac{d_{1/4}(n)}{n}
  \bigg(\sum_{j\in J}\frac{a_j\Gamma(j+1)}{(\log y)^j}
  \frac{1}{2\pi i}\int_{(1/\log K)}
  \Big(\frac{y}{n}\Big)^u
  \frac{1}{\zeta(1+2u)^{1/8}}\frac{du}{u^{j+1}}\bigg)^2\\
&\qquad+O\big((\log K)^{-1}\big).
\end{align*}

We use the approximation
\[
\zeta(1+2u)^{-1/8}=(2u)^{1/8}\big(1+O(|u|)\big).
\]
The contribution of the $O$-term is $\ll (\log K)^{-1}$. So 
\begin{align*}
\mathbb E_K[\mathcal M^2]
&=\frac{2^{1/4}}{\zeta(\frac32)}
  \sum_{n\leq y}\frac{d_{1/4}(n)}{n}
  \bigg(\sum_{j\in J}\frac{a_j\Gamma(j+1)}{(\log y)^j}
  \frac{1}{2\pi i}\int_{(1/\log K)}
  \Big(\frac{y}{n}\Big)^u\frac{du}{u^{j+7/8}}\bigg)^2+O\big((\log K)^{-1}\big).
\end{align*}
The expression inside the bracket is
\begin{align*}
\sum_{j\in J}\frac{a_j\Gamma(j+1)}{(\log y)^j}
  \frac{(\log y/n)^{j-1/8}}{\Gamma(j+7/8)}
&=\frac{1}{\Gamma(\frac78)}\sum_{j\in J}\frac{ja_j}{(\log y)^j}
  \int_0^{\log\frac{y}{n}} t^{j-1}
  \Big(\log\frac{y}{n}-t\Big)^{-1/8}dt\\
&=\frac{1}{\Gamma(\frac78)(\log y)^{1/8}}
  \int_0^{\frac{\log y/n}{\log y}} P'(x)
  \Big(\frac{\log y/n}{\log y}-x\Big)^{-1/8}dx,
\end{align*}
by \eqref{gammaform} and \eqref{beta} with $a=j$ and $b=7/8$. Hence
\begin{align*}
\mathbb E_K[\mathcal M^2]
&=\frac{2^{1/4}}{\zeta(\frac32)\Gamma(\frac78)^2(\log y)^{1/4}}
  \sum_{n\leq y}\frac{d_{1/4}(n)}{n}
  \bigg(\int_0^{\frac{\log y/n}{\log y}} P'(x)
  \Big(\frac{\log y/n}{\log y}-x\Big)^{-1/8}dx\bigg)^2\\
&\qquad+O\big((\log K)^{-1}\big).
\end{align*}
By Lemma \ref{lemma:EulerMacCross} we obtain the proposition.

\section{Evaluating $\mathbb E_K[L^2\mathcal M^4]$}
\label{sec:second}
Denote
\begin{align*}
    G(a,b,c,d)&:=\idotsint\limits_{\substack{t_j\geq 0,1\leq j\leq 6\\x_j\geq 0,1\leq j\leq 4\\t_1+t_2+t_3+x_1\leq 1\\t_1+t_4+t_5+x_2\leq 1\\t_2+t_4+t_6+x_3\leq 1\\t_3+t_5+t_6+x_4\leq 1}}\bigg(\prod_{j=1}^{6}t_j\bigg)^{-3/4}P''(x_1)P''(x_2)P''(x_3)P''(x_4) \\
&\quad\times (1-t_1-t_2-t_3-x_1)^{a}(1-t_1-t_4-t_5-x_2)^{b}\\
&\quad\times (1-t_2-t_4-t_6-x_3)^{c}(1-t_3-t_5-t_6-x_4)^{d}dx_1dx_2dx_3dx_4\prod_{j=1}^6dt_j.
\end{align*}
We shall prove the following result in this section.

\begin{proposition}\label{mainprop2}
For every 
\begin{equation}\label{formulaeta2}
0<\xi_2<\frac12\min\Big\{1,\min J-\frac98\Big\},
\end{equation}
we have
\begin{equation}\label{defcalS2}
 \mathbb E_K[L^2\mathcal M^4]
 =C+O_\varepsilon\big(K^{-5/2+16\vartheta+\varepsilon}\big)+O_\varepsilon\big(K^{-1+4\vartheta+\varepsilon}\big)
   +O\big((\log K)^{-\xi_2}\big),
\end{equation}
where
\begin{align*}
    C&=\frac{\sqrt{2}}{24\vartheta^3\Gamma(\frac14)^6\Gamma(\frac78)^4}
       G(-\tfrac18,-\tfrac18,-\tfrac18,-\tfrac18)
       +\frac{\sqrt{2}}{2\vartheta^2\Gamma(\frac14)^6\Gamma(\frac78)^3\Gamma(\frac{15}{8})}
       G(-\tfrac18,-\tfrac18,-\tfrac18,\tfrac78)\\
    &\quad+\frac{\sqrt{2}}{2\vartheta\Gamma(\frac14)^6\Gamma(\frac78)^3\Gamma(\frac{23}{8})}
       G(-\tfrac18,-\tfrac18,-\tfrac18,\tfrac{15}{8})
       +\frac{3\sqrt{2}}{2\vartheta\Gamma(\frac14)^6\Gamma(\frac78)^2\Gamma(\frac{15}{8})^2}
       G(-\tfrac18,-\tfrac18,\tfrac78,\tfrac78)\\
    &\quad+\frac{3\sqrt{2}}{2\Gamma(\frac14)^6\Gamma(\frac78)^2\Gamma(\frac{15}{8})\Gamma(\frac{23}{8})}
       G(-\tfrac18,-\tfrac18,\tfrac78,\tfrac{15}{8})
       +\frac{\sqrt{2}}{\Gamma(\frac14)^6\Gamma(\frac78)\Gamma(\frac{15}{8})^3}
       G(-\tfrac18,\tfrac78,\tfrac78,\tfrac78)\\
    &\quad-\frac{\sqrt{2}}{2\Gamma(\frac14)^6\Gamma(\frac78)^3\Gamma(\frac{31}{8})}
       G(-\tfrac18,-\tfrac18,-\tfrac18,\tfrac{23}{8}).
\end{align*}
\end{proposition}

We first need the following twisted second moment, which is a consequence of Theorem 1.2 in \cite{BF}.

\begin{lemma}\label{symmetric2}
Uniformly for $r\ll K^{5/4-\varepsilon}$, we have
\begin{align}  \label{formulasymmetric2}
&\mathbb E_K[L^2\lambda_f(r^2)]
=\frac{1}{\sqrt r}
  \sum_{\substack{d_1d_2^2\mid r^2\\ d_1\text{ squarefree}}}
  \frac{1}{\sqrt{d_1}}
  \bigg((\log K)\,Q_1\Big(\log\frac{K}{d_1d_2}\Big)
  -(\log r)\,Q_1\Big(\log\frac{K}{d_1d_2}\Big)  \\
&\qquad-Q_2\Big(\log\frac{K}{d_1d_2}\Big)
  +Q_3\Big(\log\frac{K}{d_1},\log d_2\Big)\bigg)+O_\varepsilon\big(K^{-5/2+\varepsilon}r^{3/2}\big)+O_\varepsilon\big(K^{-1+\varepsilon}r^{-1/2}\big),\nonumber
\end{align}
where
\begin{align}
Q_1(x)&=\frac{1}{2}x^2+C_{11}x+C_{10},
  \label{formulaQ1}\\
Q_2(x)&=\frac{1}{6}x^3+C_{22}x^2+C_{21}x+C_{20},
  \label{formulaQ2}\\
Q_3(x,w)&=w\,Q_1(x-w),
\end{align}
for some constants $C_{11},C_{10},C_{22},C_{21},C_{20}$ depending on $\Phi$.
\end{lemma}
\begin{proof}
From Theorem 1.2 in \cite{BF} and \eqref{eq:total-harmonic-weight}, we have
\begin{align*}
\mathbb E_K[L^2\lambda_f(r^2)]
&=\frac{1}{\sqrt{r}}
  \sum_{\substack{d_1d_2^2\mid r^2\\ d_1\text{ squarefree}}}
  \frac{1}{\sqrt{d_1}}
  \bigg(\log\frac{Kd_2}{r}\,Q_1\Big(\log\frac{K}{d_1d_2}\Big)-Q_2\Big(\log\frac{K}{d_1d_2}\Big)\bigg)\\
&\qquad
+O_\varepsilon\big(K^{-5/2+\varepsilon}r^{3/2}\big)+O_\varepsilon\big(K^{-1+\varepsilon}r^{-1/2}\big),
\end{align*}
with some $Q_1,Q_2$ of the forms in \eqref{formulaQ1} and \eqref{formulaQ2}. Writing
    \begin{align*}
        \log\frac{Kd_2}{r}=\log K-\log r+\log d_2
    \end{align*}
    we obtain the lemma.
\end{proof}

In view of Lemma~\ref{lem:hecke1} and the Hecke relation we have
\begin{align*}
\mu_{1/2,f}(n_1)\mu_{1/2,f}(n_2)\mu_{1/2,f}(n_3)\mu_{1/2,f}(n_4)&=\sum_{\substack{r_1| n_1n_2\\r_2|n_3n_4}}c_{r_1}(n_1,n_2)c_{r_2}(n_3,n_4)\,\lambda_f(r_1^2)\lambda_f(r_2^2)\\
&=\sum_{\substack{r_1| n_1n_2\\r_2|n_3n_4}}c_{r_1}(n_1,n_2)c_{r_2}(n_3,n_4)\sum_{g|(r_1^2,r_2^2)}\lambda_f\Big(\frac{r_1^2r_2^2}{g^2}\Big).
\end{align*}
Hence expanding $\mathcal M^4$ using \eqref{moll2} leads to
\begin{align*}
\mathbb E_K[L^2\mathcal M^4]
&=\sum_{n_1,n_2,n_3,n_4\le y}
  \frac{P_{n_1}P_{n_2}P_{n_3}P_{n_4}}{\sqrt{n_1n_2n_3n_4}}
  \sum_{\substack{r_1\mid n_1n_2\\ r_2\mid n_3n_4}}
  c_{r_1}(n_1,n_2)c_{r_2}(n_3,n_4)\sum_{g\mid(r_1^2,r_2^2)}
  \mathbb E_K\Big[L^2\lambda_f\Big(\frac{r_1^2r_2^2}{g^2}\Big)\Big].
\end{align*}
We next apply Lemma \ref{symmetric2}, since $r_1r_2/g\le y^4=K^{8\vartheta}$ and $8\vartheta<5/4$. By the bound on $c_r(n_1,n_2)$ in Lemma \ref{lem:hecke1}, the contribution of the $O$-term in \eqref{formulasymmetric2} is $O_\varepsilon(K^{-5/2+\varepsilon}y^8)+O_\varepsilon(K^{-1+\varepsilon}y^2)$. So
\begin{align*}
&\mathbb E_K[L^2\mathcal M^4]
=
  \sum_{j_1,j_2,j_3,j_4\in J}
  \frac{\prod_{i=1}^4 a_{j_i}\Gamma(j_i+1)}
       {(\log y)^{j_1+j_2+j_3+j_4}}
  \frac{1}{(2\pi i)^4}\int_{(2)}\cdots\int_{(2)}\\
&\qquad\times y^{u_1+u_2+u_3+u_4}
  \sum_{n_1,n_2,n_3,n_4}
  \frac{1}{n_1^{1/2+u_1}n_2^{1/2+u_2}n_3^{1/2+u_3}n_4^{1/2+u_4}}
  \sum_{\substack{r_1\mid n_1n_2\\ r_2\mid n_3n_4}}
  \frac{c_{r_1}(n_1,n_2)c_{r_2}(n_3,n_4)}{\sqrt{r_1r_2}}\\
&\qquad\times\sum_{g\mid(r_1^2,r_2^2)}
  \sum_{\substack{d_1d_2^2\mid r_1^2r_2^2/g^2\\ d_1\text{ squarefree}}}
  \frac{\sqrt{g}}{\sqrt{d_1}}
  \bigg((\log K)Q_1\Big(\log\frac{K}{d_1d_2}\Big)
  +\log\frac{g}{r_1r_2}\,Q_1\Big(\log\frac{K}{d_1d_2}\Big)\\
&\qquad\qquad-Q_2\Big(\log\frac{K}{d_1d_2}\Big)
  +Q_3\Big(\log\frac{K}{d_1},\log d_2\Big)\bigg)
  \frac{du_1du_2du_3du_4}
       {u_1^{j_1+1}u_2^{j_2+1}u_3^{j_3+1}u_4^{j_4+1}}\\
&\qquad+O_\varepsilon\big(K^{-5/2+\varepsilon}y^8\big)
                         +O_\varepsilon\big(K^{-1+\varepsilon}y^2\big),
\end{align*}
where we have used \eqref{Pform}. 


We need the following results.

\begin{lemma}\label{secondsum}
Let
\begin{align}\label{defT2}
T_2(\alpha,\beta;n)&=\sum_{j\in J}\frac{a_j\Gamma(j+1)}{(\log y)^{j}}\\
&\qquad\times\frac{1}{2\pi i}\int_{(c/\log y)}\Big(\frac{y}{n}\Big)^u\frac{1}{\zeta(1+2u)^{1/8}\zeta(1+\alpha+u)^{1/2}\zeta(1+\beta+u)^{1/2}}\frac{du}{u^{j+1}},\nonumber
\end{align}
where $c>2 \max\{|\alpha|,|\beta|\} \log y$.
Then for every $\xi_2$ satisfying \eqref{formulaeta2}, we have
\begin{align*}
&\sum_{\substack{n_1n_2n_3,n_1n_4n_5\leq y\\n_2n_4n_6,n_3n_5n_6\leq y}}\frac{\prod_{j=1}^{6}d_{1/4}(n_j)}{\prod_{j=1}^{6}n_j^{1+\gamma_j}}\\
&\quad\times T_2(\alpha_1,\beta_1;n_1n_2n_3)T_2(\alpha_2,\beta_2;n_1n_4n_5)T_2(\alpha_3,\beta_3;n_2n_4n_6)T_2(\alpha_4,\beta_4;n_3n_5n_6)\\
&=\frac{\sqrt{2}}{\Gamma(\frac14)^6(\log y)^{3}}\sum_{\substack{\ell_{j,1},\ell_{j,2}\geq 0\\1\leq j\leq 4}}\prod_{j=1}^4\binom{1/2}{\ell_{j,1}}\binom{1/2}{\ell_{j,2}}\frac{(\alpha_j\log y)^{\ell_{j,1}}(\beta_j\log y)^{\ell_{j,2}}}{\Gamma(\ell_{j,1}+\ell_{j,2}+7/8)}\\
&\quad\times \idotsint\limits_{\substack{t_j\geq 0,1\leq j\leq 6\\x_j\geq 0,1\leq j\leq 4\\t_1+t_2+t_3+x_1\leq 1\\t_1+t_4+t_5+x_2\leq 1\\t_2+t_4+t_6+x_3\leq 1\\t_3+t_5+t_6+x_4\leq 1
    }}y^{-\sum_{j=1}^{6}\gamma_j t_j}\bigg(\prod_{j=1}^{6}t_j\bigg)^{-3/4}P''(x_1)P''(x_2)P''(x_3)P''(x_4) \\
&\quad\times (1-t_1-t_2-t_3-x_1)^{\ell_{1,1}+\ell_{1,2}-1/8}(1-t_1-t_4-t_5-x_2)^{\ell_{2,1}+\ell_{2,2}-1/8}\\
&\quad\times (1-t_2-t_4-t_6-x_3)^{\ell_{3,1}+\ell_{3,2}-1/8}(1-t_3-t_5-t_6-x_4)^{\ell_{4,1}+\ell_{4,2}-1/8}dx_1dx_2dx_3dx_4\prod_{j=1}^6dt_j\\
&\quad+O\big((\log y)^{-3-\xi_2}\big),
\end{align*}
uniformly for $\alpha_j,\beta_j\ll (\log y)^{-1}$, $1\leq j\leq 4$, and $\gamma_j\ll(\log y)^{-1}$, $1\leq j\leq 6$.
\end{lemma}
\begin{proof}
For $|\Im( u)|\leq(\log y)^{-1/2}$, we argue as in the proof of Lemma~\ref{lemmaD1} and we have 
\[
\zeta(1+2u)^{-1/8}\zeta(1+\alpha+u)^{-1/2}\zeta(1+\beta+u)^{-1/2}=(2u)^{1/8}(\alpha+u)^{1/2}(\beta+u)^{1/2}\big(1+O((\log y)^{-1/2})\big).
\]
For $|\Im( u)| >(\log y)^{-1/2}$, we have that the tail from the $j$-term is bounded by\footnote{This is where we need $j>9/8$ for $j\in J$.}
\begin{align*}
    (\log y)^{-j} \int_{(\log y)^{-1/2}}^{\infty} t^{9/8-j-1} \, dt \ll (\log y)^{-\frac{9}{8}- \frac{j-9/8}{2}}.
\end{align*}
Again as in the proof of Lemma ~\ref{lemmaD1}, we have 
\begin{align*}
& T_2(\alpha,\beta;n)=2^{1/8}\sum_{j\in J}\frac{a_j\Gamma(j+1)}{(\log y)^{j}}\frac{1}{2\pi i}\int_{(c/\log y)}\Big(\frac{y}{n}\Big)^u(\alpha+u)^{1/2}(\beta+u)^{1/2}\frac{du}{u^{j+7/8}}\\
 &\qquad+O \big( (\log y)^{-9/8-\xi_2} \big)\\
&=2^{1/8}\sum_{\ell_1,\ell_2\geq 0}\binom{1/2}{\ell_1}\binom{1/2}{\ell_2}\alpha^{\ell_1}\beta^{\ell_2}\sum_{j\in J}\frac{a_j\Gamma(j+1)}{(\log y)^{j}}\frac{1}{2\pi i}\int_{(c/\log y)}\Big(\frac{y}{n}\Big)^u\frac{du}{u^{\ell_1+\ell_2+j-1/8}}\\
&\qquad+O \big( (\log y)^{-9/8-\xi_2} \big)\\
&=2^{1/8}\sum_{\ell_1,\ell_2\geq 0}\binom{1/2}{\ell_1}\binom{1/2}{\ell_2}\alpha^{\ell_1}\beta^{\ell_2}\sum_{j\in J}\frac{a_j\Gamma(j+1)}{(\log y)^{j}}\frac{(\log y/n)^{\ell_1+\ell_2+j-9/8}}{\Gamma(\ell_1+\ell_2+j-1/8)}+O \big( (\log y)^{-9/8-\xi_2} \big),
\end{align*}
where the last expression follows from \eqref{gammaform}. 

From \eqref{beta} we have
\begin{align*}
    &\sum_{j\in J}\frac{a_j\Gamma(j+1)}{(\log y)^{j}}\frac{(\log y/n)^{\ell_1+\ell_2+j-9/8}}{\Gamma(\ell_1+\ell_2+j-1/8)}\\
    &\qquad=\frac{1}{\Gamma(\ell_1+\ell_2+7/8)}\sum_{j\in J}\frac{j(j-1)a_j}{(\log y)^{j}}\int_{0}^{\log\frac{y}{n}}t^{j-2}\Big(\log\frac{y}{n}-t\Big)^{\ell_1+\ell_2-1/8}dt\\
    &\qquad=\frac{(\log y)^{\ell_1+\ell_2-9/8}}{\Gamma(\ell_1+\ell_2+7/8)}\int_{0}^{\frac{\log y/n}{\log y}}P''(x)\Big(\frac{\log y/n}{\log y}-x\Big)^{\ell_1+\ell_2-1/8}dx,
\end{align*}
with the choice $a=j-1$ and $b=\ell_1+\ell_2+7/8$. So
\begin{align*}
    T_2(\alpha,\beta;n)&=\frac{2^{1/8}}{(\log y)^{9/8}}\sum_{\ell_1,\ell_2\geq 0}\binom{1/2}{\ell_1}\binom{1/2}{\ell_2}\frac{(\alpha\log y)^{\ell_1}(\beta\log y)^{\ell_2}}{\Gamma(\ell_1+\ell_2+7/8)}\\
    &\qquad\times\int_{0}^{\frac{\log y/n}{\log y}}P''(x)\Big(\frac{\log y/n}{\log y}-x\Big)^{\ell_1+\ell_2-1/8}dx+O \big( (\log y)^{-9/8-\xi_2} \big),
\end{align*}
and hence
\begin{align*}
&\sum_{\substack{n_1n_2n_3,n_1n_4n_5\leq y\\n_2n_4n_6,n_3n_5n_6\leq y}}\frac{\prod_{j=1}^{6}d_{1/4}(n_j)}{\prod_{j=1}^{6}n_j^{1+\gamma_j}}\\
&\quad\times T_2(\alpha_1,\beta_1;n_1n_2n_3)T_2(\alpha_2,\beta_2;n_1n_4n_5)T_2(\alpha_3,\beta_3;n_2n_4n_6)T_2(\alpha_4,\beta_4;n_3n_5n_6)\\
&=\frac{\sqrt{2}}{(\log y)^{9/2}}\sum_{\substack{\ell_{j,1},\ell_{j,2}\geq 0\\1\leq j\leq 4}}\prod_{j=1}^4\binom{1/2}{\ell_{j,1}}\binom{1/2}{\ell_{j,2}}\frac{(\alpha_j\log y)^{\ell_{j,1}}(\beta_j\log y)^{\ell_{j,2}}}{\Gamma(\ell_{j,1}+\ell_{j,2}+7/8)}\\
&\quad\times \sum_{\substack{n_1n_2n_3,n_1n_4n_5\leq y\\n_2n_4n_6,n_3n_5n_6\leq y}}\frac{\prod_{j=1}^{6}d_{1/4}(n_j)}{\prod_{j=1}^{6}n_j^{1+\gamma_j}}\int_{0}^{\frac{\log y/n_1n_2n_3}{\log y}} \int_{0}^{\frac{\log y/n_1n_4n_5}{\log y}}\int_{0}^{\frac{\log y/n_2n_4n_6}{\log y}} \int_{0}^{\frac{\log y/n_3n_5n_6}{\log y}} \\
&\quad\times P''(x_1)P''(x_2)P''(x_3)P''(x_4)\Big(\frac{\log y/n_1n_2n_3}{\log y}-x_1\Big)^{\ell_{1,1}+\ell_{1,2}-1/8}\\
&\quad\times\Big(\frac{\log y/n_1n_4n_5}{\log y}-x_2\Big)^{\ell_{2,1}+\ell_{2,2}-1/8}\Big(\frac{\log y/n_2n_4n_6}{\log y}-x_3\Big)^{\ell_{3,1}+\ell_{3,2}-1/8}\\
&\quad\times\Big(\frac{\log y/n_3n_5n_6}{\log y}-x_4\Big)^{\ell_{4,1}+\ell_{4,2}-1/8}dx_1dx_2dx_3dx_4++O\big((\log y)^{-3-\xi_2}\big).
\end{align*}
Applying Lemma \ref{EM2} we obtain the lemma.
\end{proof}

\begin{lemma}\label{lemmaD2}
Let
\begin{align}\label{formulaD2}
&D_2(s_1,s_2,\ldots,s_6)=K^{s_1}\sum_{j_1,j_2,j_3,j_4\in J}\frac{a_{j_1}a_{j_2}a_{j_3}a_{j_4}\Gamma(j_1+1)\Gamma(j_2+1)\Gamma(j_3+1)\Gamma(j_4+1)}{(\log y)^{j_1+j_2+j_3+j_4}}\nonumber\\
&\qquad\times\frac{1}{(2\pi i)^4}\int_{(2)}\cdots\int_{(2)}y^{u_1+u_2+u_3+u_4}\sum_{n_1,n_2,n_3,n_4}\frac{1}{n_1^{1/2+u_1}n_2^{1/2+u_2}n_3^{1/2+u_3}n_4^{1/2+u_4}}\\
&\qquad\times \sum_{\substack{r_1| n_1n_2\\r_2|n_3n_4}}\frac{c_{r_1}(n_1,n_2)c_{r_2}(n_3,n_4)}{r_1^{1/2+s_2}r_2^{1/2+s_3}}\sum_{g|(r_1^2,r_2^2)}\sum_{\substack{d_1d_2^2|r_1^2r_2^2/g^2\\d_1\,\square\text{-free}}}\frac{g^{1/2+s_4}}{d_1^{1/2+s_5}d_2^{s_6}}\frac{du_1du_2du_3du_4}{u_1^{j_1+1}u_2^{j_2+1}u_3^{j_3+1}u_4^{j_4+1}}.\nonumber
\end{align}
Then for every $\xi_2$ satisfying \eqref{formulaeta2}, we have 
\begin{align*}
&D_2(s_1,s_2,\ldots,s_6)=c(s_1,s_2,\ldots,s_6)+O\big((\log y)^{-3-\xi_2}\big),
    \end{align*}
    uniformly for $s_j\ll(\log y)^{-1}$, where
\begin{align}\label{cformula}
    &c(s_1,s_2,\ldots,s_6)=\frac{\sqrt{2}K^{s_1}}{\Gamma(\frac14)^6(\log y)^{3}}\sum_{\substack{\ell_{j,1},\ell_{j,2}\geq 0\\1\leq j\leq 4}}\prod_{j=1}^2\binom{1/2}{\ell_{j,1}}\binom{1/2}{\ell_{j,2}}\frac{(s_2\log y)^{\ell_{j,1}}((s_2+s_6)\log y)^{\ell_{j,2}}}{\Gamma(\ell_{j,1}+\ell_{j,2}+7/8)}\nonumber\\
    &\quad\times\prod_{k=3}^4\binom{1/2}{\ell_{k,1}}\binom{1/2}{\ell_{k,2}}\frac{(s_3\log y)^{\ell_{k,1}}((s_3+s_6)\log y)^{\ell_{k,2}}}{\Gamma(\ell_{k,1}+\ell_{k,2}+7/8)}\nonumber\\
&\quad\times \idotsint\limits_{\substack{t_j\geq 0,1\leq j\leq 6\\x_j\geq 0,1\leq j\leq 4\\t_1+t_2+t_3+x_1\leq 1\\t_1+t_4+t_5+x_2\leq 1\\t_2+t_4+t_6+x_3\leq 1\\t_3+t_5+t_6+x_4\leq 1
    }}y^{-(s_2+s_3-2s_4)\sum_{j=2}^5t_j}\bigg(\prod_{j=1}^{6}t_j\bigg)^{-3/4}P''(x_1)P''(x_2)P''(x_3)P''(x_4) \\
&\quad\times (1-t_1-t_2-t_3-x_1)^{\ell_{1,1}+\ell_{1,2}-1/8}(1-t_1-t_4-t_5-x_2)^{\ell_{2,1}+\ell_{2,2}-1/8}\nonumber\\
&\quad\times (1-t_2-t_4-t_6-x_3)^{\ell_{3,1}+\ell_{3,2}-1/8}(1-t_3-t_5-t_6-x_4)^{\ell_{4,1}+\ell_{4,2}-1/8}dx_1dx_2dx_3dx_4\prod_{j=1}^6dt_j.\nonumber
\end{align}
\end{lemma}
\begin{proof}
From the multiplicativity of $c_r(n_1,n_2)$ in Lemma~\ref{lem:hecke1}, we have that the sum over $n_1,n_2,n_3,n_4$ in \eqref{formulaD2} is
\begin{align}
&\prod_{p}\sum_{n_1,n_2,n_3,n_4\geq 0}\sum_{\substack{r_1\leq  n_1+n_2\\r_2\leq n_3+n_4}}\sum_{\substack{g\leq 2r_1\\g\leq 2r_2}}\sum_{\substack{d_1+2d_2\leq2(r_1+r_2-g)\\d_1\in\{0,1\}}}\label{ep2}\\
&\qquad\times \frac{c_{p^{r_1}}(p^{n_1},p^{n_2})c_{p^{r_2}}(p^{n_3},p^{n_4})}{p^{n_1(1/2+u_1)+n_2(1/2+u_2)+n_3(1/2+u_3)+n_4(1/2+u_4)+r_1(1/2+s_2)+r_2(1/2+s_3)-g(1/2+s_4)+d_1(1/2+s_5)+d_2s_6}}.\nonumber
\end{align}
By \eqref{formulac} we have that this is
\begin{align}
&B_2(\underline{s};\underline{u})\frac{\zeta(1+u_1+u_2)^{1/4}\zeta(1+u_3+u_4)^{1/4}\prod_{j=1}^{2}\prod_{k=3}^{4}\zeta(1+u_j+u_k+s_2+s_3-2s_4)^{1/4}}{\prod_{j=1}^{4}\zeta(1+2u_j)^{1/8}} \nonumber \\
&\qquad\times\frac{1}{\zeta(1+u_1+s_2)^{1/2}\zeta(1+u_1+s_2+s_6)^{1/2}\zeta(1+u_2+s_2)^{1/2}\zeta(1+u_2+s_2+s_6)^{1/2}} \nonumber \\
&\qquad\times \frac{1}{\zeta(1+u_3+s_3)^{1/2}\zeta(1+u_3+s_3+s_6)^{1/2}\zeta(1+u_4+s_3)^{1/2}\zeta(1+u_4+s_3+s_6)^{1/2}},\label{b2euler}
\end{align}
for some arithmetic factor $B_2(\underline{s};\underline{u})$ converging absolutely in a product of half-planes containing the origin. 

Arguing as before, we can move the contours to $\Re(u_j)=c/ \log y$ for $1\leq j\leq 4$, with $c$ large enough, and replace $B_2(\underline{s};\underline{u})$ by $B_2(\underline{0};\underline{0})$ at the cost of an error of size $O((\log y)^{-3-\xi_2})$.
We next write the zeta factors in the numerator in their Dirichlet series and reverse the order of the sum and integral.  We shall verify in Section \ref{arithmrticalfactor2} that $B_2(\underline{0};\underline{0})=1$, a result we now use freely. In doing so the variables $u_j$, for $1\leq j\leq 4$, are now separated and we obtain that
\begin{align*}
&D_2(s_1,s_2,\ldots,s_6)=K^{s_1}\sum_{\substack{n_1n_2n_3,n_1n_4n_5\leq y\\
                     n_2n_4n_6,n_3n_5n_6\leq y}}\frac{\prod_{j=1}^6d_{1/4}(n_j)}{n_1(n_2n_3n_4n_5)^{1+s_2+s_3-2s_4}n_6}\\
                     &\ \times T_2(s_2,s_2+s_6;n_1n_2n_3)T_2(s_2,s_2+s_6;n_1n_4n_5)T_2(s_3,s_3+s_6;n_2n_4n_6)T_2(s_3,s_3+s_6;n_3n_5n_6)\\
                     &\ +O\big((\log y)^{-3-\xi_2}\big),
\end{align*}
where
$T_2(\alpha,\beta;n)$ is defined in \eqref{defT2}.
Here the summation over $n_j$ has been truncated to $n_1n_2n_3,n_1n_4n_5,n_2n_4n_6,n_3n_5n_6\leq y$, otherwise we can move the corresponding contours far to the right. Applying Lemma \ref{secondsum} we obtain the result.
%
%
%
%
%
\end{proof}

Let
\begin{align*}
    E(s_1,s_2)=D_2(s_1,s_2,s_2,s_2,s_1,s_1),\qquad F(s_1,s_2)=D_2(s_1,0,0,0,s_1,s_2),
\end{align*}
and let
\begin{align*}
    e(s_1,s_2)=c(s_1,s_2,s_2,s_2,s_1,s_1),\qquad f(s_1,s_2)=c(s_1,0,0,0,s_1,s_2),
\end{align*}
where $c(\underline{s})$ is defined in \eqref{cformula}. Then from Lemma \ref{lemmaD2} we have
\begin{align}
E(s_1,s_2)&=e(s_1,s_2)+O\big((\log y)^{-3-\xi_2}\big),\label{Ee}\\
F(s_1,s_2)&=f(s_1,s_2)+O\big((\log y)^{-3-\xi_2}\big),\label{Ff}
\end{align}
uniformly for $s_1,s_2\ll(\log y)^{-1}$.

By Lemma \ref{symmetric2} and \eqref{formulaD2} we obtain that
\begin{align*}
\mathbb E_K[L^2\mathcal M^4]
&=(\log K)Q_1\Big(\frac{d}{ds_1}\Big)
  E(s_1,0)\Big|_{s_1=0}
  +Q_1\Big(\frac{\partial}{\partial s_1}\Big)
  \frac{\partial}{\partial s_2}
  E(s_1,s_2)\Big|_{s_1=s_2=0}\\
&\qquad\qquad-Q_2\Big(\frac{d}{ds_1}\Big)
  E(s_1,0)\Big|_{s_1=0}
  +Q_3\Big(\frac{\partial}{\partial s_1},
           -\frac{\partial}{\partial s_2}\Big)
  F(s_1,s_2)\Big|_{s_1=s_2=0}\\
&\qquad+O_\varepsilon(K^{-5/2+\varepsilon}y^8)
       +O_\varepsilon(K^{-1+\varepsilon}y^2).
\end{align*}
Since $E(s_1,s_2),F(s_1,s_2)$ are holomorphic with respect to $s_1,s_2$ small, the derivatives above can
be obtained as integrals of radii $\asymp (\log K)^{-1}$ around the points $s_1=s_2=0$. Hence,
\begin{equation} \label{4MT}
\begin{split}
\mathbb E_K[L^2\mathcal M^4]
&=(\log K)Q_1\Big(\frac{d}{ds_1}\Big)
  e(s_1,0)\Big|_{s_1=0}
  +Q_1\Big(\frac{\partial}{\partial s_1}\Big)
  \frac{\partial}{\partial s_2}
  e(s_1,s_2)\Big|_{s_1=s_2=0}\\
&\qquad\qquad-Q_2\Big(\frac{d}{ds_1}\Big)
  e(s_1,0)\Big|_{s_1=0}
  +Q_3\Big(\frac{\partial}{\partial s_1},
                        -\frac{\partial}{\partial s_2}\Big)
  f(s_1,s_2)\Big|_{s_1=s_2=0}\\
&\qquad+O_\varepsilon(K^{-5/2+\varepsilon}y^8)
       +O_\varepsilon(K^{-1+\varepsilon}y^2)
       +O\big((\log K)^{-\xi_2}\big),
\end{split}
\end{equation}
by \eqref{Ee} and \eqref{Ff}.

To evaluate the first term, we note that if $Q(x)=\sum_{j=0}^{d} c_jx^j$, then
\begin{align*}
Q\Big(\frac{d}{ds}\Big)
  K^s(s\log y)^\ell\Big|_{s=0}&=\sum_{j=\ell}^dc_j\ell!\binom{j}{\ell}(\log K)^{j-\ell}(\log y)^{\ell}\\
  &=\mathbf{1}_{\ell\leq d}c_d\ell!\binom{d}{\ell}(\log K)^{d-\ell}(\log y)^{\ell}+O\big((\log K)^{d-1}\big).
\end{align*}
Since
\begin{align*}
    e(s_1,0)&=\frac{\sqrt{2}K^{s_1}}{\Gamma(\frac14)^6(\log y)^{3}}\sum_{\substack{\ell_{j,2}\geq 0\\1\leq j\leq 4}}\bigg(\prod_{j=1}^4\binom{1/2}{\ell_{j,2}}\frac{1}{\Gamma(\ell_{j,2}+7/8)}\bigg)\\
    &\qquad\times(s_1\log y)^{\ell_{1,2}+\ldots+\ell_{4,2}}G(\ell_{1,2}-\tfrac18,\ell_{2,2}-\tfrac18,\ell_{3,2}-\tfrac18,\ell_{4,2}-\tfrac18),
\end{align*}
and $Q_1(x)=x^2/2+C_{11}x+C_{10}$, it follows that
\begin{align*}
 &(\log K)Q_1\Big(\frac{d}{ds_1}\Big)
  e(s_1,0)\Big|_{s_1=0}=   \frac{\sqrt{2}}{2\Gamma(\frac14)^6}\sum_{\substack{\ell_{j,2}\geq 0\\1\leq j\leq 4\\\ell_{1,2}+\ldots+\ell_{4,2}\leq 2}}\bigg(\prod_{j=1}^4\binom{1/2}{\ell_{j,2}}\frac{1}{\Gamma(\ell_{j,2}+7/8)}\bigg)\\
  &\qquad\times(\ell_{1,2}+\ldots+\ell_{4,2})!\binom{2}{\ell_{1,2}+\ldots+\ell_{4,2}}(2\vartheta)^{-3+\ell_{1,2}+\ldots+\ell_{4,2}}\\
  &\qquad\times G(\ell_{1,2}-\tfrac18,\ell_{2,2}-\tfrac18,\ell_{3,2}-\tfrac18,\ell_{4,2}-\tfrac18)+O\big((\log K)^{-1}\big)\\
  &\quad= \frac{\sqrt{2}}{16\vartheta^3\Gamma(\frac14)^6\Gamma(\frac78)^4}G(-\tfrac18,-\tfrac18,-\tfrac18,-\tfrac18)+ \frac{\sqrt{2}}{2\vartheta^2\Gamma(\frac14)^6\Gamma(\frac78)^3\Gamma(\frac{15}{8})}G(-\tfrac18,-\tfrac18,-\tfrac18,\tfrac78)\\
  &\qquad- \frac{\sqrt{2}}{4\vartheta\Gamma(\frac14)^6\Gamma(\frac78)^3\Gamma(\frac{23}{8})}G(-\tfrac18,-\tfrac18,-\tfrac18,\tfrac{15}{8})+ \frac{3\sqrt{2}}{4\vartheta\Gamma(\frac14)^6\Gamma(\frac78)^2\Gamma(\frac{15}{8})^2}G(-\tfrac18,-\tfrac18,\tfrac78,\tfrac78)\\
  &\qquad+O\big((\log K)^{-1}\big).
\end{align*}

Similarly, we have
\begin{align*}
 &-Q_2\Big(\frac{d}{ds_1}\Big)
  e(s_1,0)\Big|_{s_1=0}=   -\frac{\sqrt{2}}{6\Gamma(\frac14)^6}\sum_{\substack{\ell_{j,2}\geq 0\\1\leq j\leq 4\\\ell_{1,2}+\ldots+\ell_{4,2}\leq 3}}\bigg(\prod_{j=1}^4\binom{1/2}{\ell_{j,2}}\frac{1}{\Gamma(\ell_{j,2}+7/8)}\bigg)\\
  &\qquad\times(\ell_{1,2}+\ldots+\ell_{4,2})!\binom{3}{\ell_{1,2}+\ldots+\ell_{4,2}}(2\vartheta)^{-3+\ell_{1,2}+\ldots+\ell_{4,2}}\\
  &\qquad\times G(\ell_{1,2}-\tfrac18,\ell_{2,2}-\tfrac18,\ell_{3,2}-\tfrac18,\ell_{4,2}-\tfrac18)+O\big((\log K)^{-1}\big)\\
  &\quad= -\frac{\sqrt{2}}{48\vartheta^3\Gamma(\frac14)^6\Gamma(\frac78)^4}G(-\tfrac18,-\tfrac18,-\tfrac18,-\tfrac18)- \frac{\sqrt{2}}{4\vartheta^2\Gamma(\frac14)^6\Gamma(\frac78)^3\Gamma(\frac{15}{8})}G(-\tfrac18,-\tfrac18,-\tfrac18,\tfrac78)\\
  &\qquad+ \frac{\sqrt{2}}{4\vartheta\Gamma(\frac14)^6\Gamma(\frac78)^3\Gamma(\frac{23}{8})}G(-\tfrac18,-\tfrac18,-\tfrac18,\tfrac{15}{8})- \frac{3\sqrt{2}}{4\vartheta\Gamma(\frac14)^6\Gamma(\frac78)^2\Gamma(\frac{15}{8})^2}G(-\tfrac18,-\tfrac18,\tfrac78,\tfrac78)\\
  &\qquad- \frac{\sqrt{2}}{4\Gamma(\frac14)^6\Gamma(\frac78)^3\Gamma(\frac{31}{8})}G(-\tfrac18,-\tfrac18,-\tfrac18,\tfrac{23}{8})+ \frac{3\sqrt{2}}{4\Gamma(\frac14)^6\Gamma(\frac78)^2\Gamma(\frac{15}{8})\Gamma(\frac{23}{8})}G(-\tfrac18,-\tfrac18,\tfrac78,\tfrac{15}{8})\\
  &\qquad- \frac{\sqrt{2}}{2\Gamma(\frac14)^6\Gamma(\frac78)\Gamma(\frac{15}{8})^3}G(-\tfrac18,\tfrac78,\tfrac78,\tfrac78)+O\big((\log K)^{-1}\big).
\end{align*}

For the second and fourth terms, we note from \eqref{cformula} that
\begin{align*}
&\frac{\partial}{\partial s_2}e(s_1,s_2)\Big|_{s_2=0}=\frac{\partial}{\partial s_2}f(s_1,s_1+s_2)\Big|_{s_2=0}\\
&\qquad+\frac{\sqrt{2}K^{s_1}}{\Gamma(\frac14)^6(\log y)^{2}}\sum_{\substack{\ell_{j,1},\ell_{j,2}\geq 0\\1\leq j\leq 4\\\ell_{1,1}
+\ldots+\ell_{4,1}=1}}\bigg(\prod_{j=1}^4\binom{1/2}{\ell_{j,1}}\binom{1/2}{\ell_{j,2}}\frac{1}{\Gamma(\ell_{j,1}+\ell_{j,2}+7/8)}\bigg)\\
&\qquad\times(s_1\log y)^{\ell_{1,2}+\ldots+\ell_{4,2}}G(\ell_{1,1}+\ell_{1,2}-\tfrac18,\ell_{2,1}+\ell_{2,2}-\tfrac18,\ell_{3,1}+\ell_{3,2}-\tfrac18,\ell_{4,1}+\ell_{4,2}-\tfrac18).
\end{align*}
Since $Q_3(x,w)=w\,Q_1(x-w)$, we have
\begin{align*}
Q_1\Big(\frac{\partial}{\partial s_1}\Big)\frac{\partial}{\partial s_2}f(s_1,s_1+s_2)\Big|_{s_1=s_2=0}&=Q_1\Big(\frac{\partial}{\partial s_1}+\frac{\partial}{\partial s_2}\Big)\frac{\partial}{\partial s_2}f(s_1,s_2)\Big|_{s_1=s_2=0}\\
&=-Q_3\Big(\frac{\partial}{\partial s_1},-\frac{\partial}{\partial s_2}\Big)f(s_1,s_2)\Big|_{s_1=s_2=0},
\end{align*}
and it follows that
\begin{align*}
 &Q_1\Big(\frac{\partial}{\partial s_1}\Big)
  \frac{\partial}{\partial s_2}
  e(s_1,s_2)\Big|_{s_1=s_2=0}+Q_3\Big(\frac{\partial}{\partial s_1},
           -\frac{\partial}{\partial s_2}\Big)
  f(s_1,s_2)\Big|_{s_1=s_2=0}\\
  &\quad=\frac{\sqrt{2}}{2\Gamma(\frac14)^6}\sum_{\substack{\ell_{j,1},\ell_{j,2}\geq 0\\1\leq j\leq 4\\\ell_{1,1}+\ldots+\ell_{4,1}=1\\\ell_{1,2}+\ldots+\ell_{4,2}\leq 2}}\bigg(\prod_{j=1}^4\binom{1/2}{\ell_{j,1}}\binom{1/2}{\ell_{j,2}}\frac{1}{\Gamma(\ell_{j,1}+\ell_{j,2}+7/8)}\bigg)\\
  &\qquad\times(\ell_{1,2}+\ldots+\ell_{4,2})!\binom{2}{\ell_{1,2}+\ldots+\ell_{4,2}}(2\vartheta)^{-2+\ell_{1,2}+\ldots+\ell_{4,2}}\\
  &\qquad\times G(\ell_{1,1}+\ell_{1,2}-\tfrac18,\ell_{2,1}+\ell_{2,2}-\tfrac18,\ell_{3,1}+\ell_{3,2}-\tfrac18,\ell_{4,1}+\ell_{4,2}-\tfrac18)+O\big((\log K)^{-1}\big)\\
  &\quad= \frac{\sqrt{2}}{4\vartheta^2\Gamma(\frac14)^6\Gamma(\frac78)^3\Gamma(\frac{15}{8})}G(-\tfrac18,-\tfrac18,-\tfrac18,\tfrac78)+ \frac{\sqrt{2}}{2\vartheta\Gamma(\frac14)^6\Gamma(\frac78)^3\Gamma(\frac{23}{8})}G(-\tfrac18,-\tfrac18,-\tfrac18,\tfrac{15}{8})\\
  &\qquad+ \frac{3\sqrt{2}}{2\vartheta\Gamma(\frac14)^6\Gamma(\frac78)^2\Gamma(\frac{15}{8})^2}G(-\tfrac18,-\tfrac18,\tfrac78,\tfrac78)- \frac{\sqrt{2}}{4\Gamma(\frac14)^6\Gamma(\frac78)^3\Gamma(\frac{31}{8})}G(-\tfrac18,-\tfrac18,-\tfrac18,\tfrac{23}{8})\\
  &\qquad+ \frac{3\sqrt{2}}{4\Gamma(\frac14)^6\Gamma(\frac78)^2\Gamma(\frac{15}{8})\Gamma(\frac{23}{8})}G(-\tfrac18,-\tfrac18,\tfrac78,\tfrac{15}{8})+ \frac{3\sqrt{2}}{2\Gamma(\frac14)^6\Gamma(\frac78)\Gamma(\frac{15}{8})^3}G(-\tfrac18,\tfrac78,\tfrac78,\tfrac78)\\
  &\qquad+O\big((\log K)^{-1}\big).
\end{align*}
Adding the contributions of the four main terms in \eqref{4MT} gives Proposition \ref{mainprop2}.

\subsection{The arithmetical factor}\label{arithmrticalfactor2}

Here we will prove that $B_2(\underline{0};\underline{0})=1$.

\begin{lemma}
We have that
$$B_2(\underline{0};\underline{0})=1.$$
    \end{lemma}
\begin{proof}    
    Let 
$$ C_r(T) :=\sum_{\substack{a,b\ge0\\a+b\ge r}}
c_{p^r}(p^a,p^b)T^{a+b}.$$
Using equation \eqref{cpr}, we have that 
$$ C_r(T) = 
  \begin{cases}
1-T^3,&r=0,\\
-T+T^2,&r=1,\\
0,&r\ge2.  
\end{cases}$$
We write the factor in the Euler product in \eqref{ep2} when $\underline{s}=\underline{u}=\underline{0}$ as 
\begin{equation} 
\label{interm}
\sum_{r_1, r_2 \geq 0} C_{r_1}(T) C_{r_2}(T) \sum_{g \leq \min \{2r_1,2r_2\}} T^{r_1+r_2-g} \sum_{\substack{d_1+2d_2\leq2(r_1+r_2-g)\\d_1\in\{0,1\}}} T^{d_1},
\end{equation}
with $T=p^{-1/2}$.
We note that 
$$ \sum_{\substack{d_1+2d_2\leq2(r_1+r_2-g)\\d_1\in\{0,1\}}} T^{d_1} = r_1+r_2-g+1 +(r_1+r_2-g)T,$$ and note also that $C_{r_1}(T), C_{r_2}(T)$ are nonzero only when $r_1, r_2 \in \{0,1\}$. 
We then get that
\begin{align*}
    \eqref{interm} &= (1-T^3)^2+2T(1-T^3)(-T+T^2)(2+T)
    \\
    &\qquad+(-T+T^2)^2\Big(T^2(3+2T)+T(2+T)+1 \Big)\\
    &= (1-T^2)^3=(1-p^{-1})^3.
\end{align*}
Using equation \eqref{b2euler} and taking the appropriate zeta factors into account finishes the proof.
\end{proof}

\section{Proof of Theorem \ref{thm2}}
\label{sec:positivity}
Recall that $L=L(1/2,\text{sym}^2 f)$ and $\mathcal M = \mathcal M (1/2,\text{sym}^2 f)$. Using the Cauchy--Schwarz inequality, we get that\footnote{This is a modification of Iwaniec and Sarnak's argument, see \cite[Theorem 7.1]{iwaniec-sarnak}.} 
\begin{align}\label{cauchy_epsilon}
\mathbb E_K[L \mathcal M^2]
&\leq \eta\,\mathbb E_K[\mathcal M^2]
   +\mathbb E_K\big[\mathbf{1}_{\{L>\eta\}}L \mathcal M^2\big]\nonumber\\
   &\leq  \eta\,\mathbb E_K[\mathcal M^2]
   +\Big(
      \mathbb E_K[\mathbf{1}_{\{L>\eta\}}]\,\mathbb E_K[L^2 \mathcal M^4]   
    \Big)^{1/2}. 
\end{align}
Using Propositions \ref{mainprop1}, \ref{mainprop1'} and \ref{mainprop2}, 
we obtain from \eqref{cauchy_epsilon} that
\[
\liminf_{K\to\infty}\mathbb P_K(L>\eta)\geq \frac{(A-\eta B)^2}{C},
\]
provided that $A>\eta B$.

For $A>0$, taking $\eta=0$ in the equation above gives
\[
\liminf_{K\to\infty}\mathbb P_K(L>0)\geq\frac{A^2}{C}.
\]
Thus, we choose $P$ to maximize $A^2/C$.

\subsection{Numerically optimizing the mollifier}\label{choice}
We used ChatGPT-6 Astra and Claude Fable 5.2 to numerically search for the choices of \(P\)
in \eqref{pdef} giving a large value of \(A^2/C\). Claude found
\[
 P(x)=24x^{5/4}-37x^{3/2}+18x^2-3x^3
\]
as a simple choice of test function close to numerically optimal. With \(\vartheta=0.156249\), numerically evaluating $A$, $B$, and $C$ gives 
\[
 A\approx18.761, \quad B \approx 1.624, \quad C\approx526.98,\quad
 \frac{A^2}{C}\approx 0.6679 > \frac{2}{3}, \quad \frac{2AB}{C} \approx 0.1156 < \frac{2}{17}.
\]
Then we find that, for all sufficiently large \(K\),
\[
 \mathbb P_K(L>\eta)
 >0.6679-\eta\cdot\frac{2}{17}.
\]
In particular, more than \(66.79\%\) 
of the central values are positive. This implies the result claimed in Theorem \ref{thm2}. 

ChatGPT found the following two choices for \(\vartheta=0.156249\).
For each choice, we evaluate $A^2/C$ and $2AB/C$ numerically. We compute these quantities at $\delta=0$; since they depend continuously on $\delta$, the inequalities in the table below hold for all sufficiently small $\delta>0$. 
\[
\renewcommand{\arraystretch}{1.2}
\begin{array}{ccc}
 P(x) & \mathbb P_K(L>0)
      & \mathbb P_K(L>\eta)\;(\eta\geq0)\\ \hline
 x^{9/8+\delta}\big(7-2x+8(1-x)^5\big)
 & >66.724\% & >0.66724-\eta\cdot\tfrac{2}{17}\\
 x^{9/8+\delta}\big(3-x+8(x-\tfrac45)^4\big)
 & >66.726\% & >0.66726-\eta\cdot\tfrac{3}{25}
\end{array}
\]
More complicated choices of \(P\) give slightly larger proportions. Since each
of the examples above suffices for Theorem~\ref{thm2}, we have not
pursued the optimal constant.

\kommentar{Using this in equation \eqref{melin2}, and using the fact that on $\Re(u)= \Re(v) =1/\log y$, we have 
\begin{equation} \label{zeta1/4} 
|\zeta(1+u+v)|^{1/4} \leq \zeta(1+2/\log y)^{1/4} \ll (\log y)^{1/4},\end{equation}
we can separate the integrals in $u$ and $v$, it is enough now to bound each of the integrals is $u$ and $v$. Now note that we have 
\begin{equation*}
(\log y)^{-j}\int_{\mathbb R}
\frac{|\zeta(1+2/\log y+2it)|^{-1/8}}{|\tfrac{1}{\log y}+it|^{j+1}}\,dt
\ll (\log y)^{-1/8}.
\end{equation*}
Combining this with \eqref{zeta1/4}, \eqref{melin2}, \eqref{expm} shows that
\begin{equation}
\label{bd1}
   \mathbb E_K[\mathcal M^2] \ll 1. 
\end{equation}
Let $C \geq 0$ be such that $\mathbb E_K[\mathcal M^2] \leq C$, for all sufficiently large $K$.
With the choice of mollifier made in section \ref{choice}, we have $A>0$ and
$A^2/B>2/3$. 

Fix \(\eta_0>0\) sufficiently small that \(A-\eta_0 C>\sqrt{2B/3}\).
From equation \eqref{cauchy_epsilon} we get that 
\[
\mathbb E_K[\mathbf{1}_{\{L_f>\eta_0\}}]
\geq
\frac{\big(\mathbb E_K[L_fM_f^2]-\eta_0 C\big)^2}
     {\mathbb E_K[L_f^2M_f^4]} > \frac{2}{3}.
\]
Hence, for all sufficiently large $K$ and every
$0<\eta\leq\eta_0$, we have
\[
\mathbb E_K[\mathbf{1}_{\{L_f>\eta\}}]
\geq \mathbb E_K[\mathbf{1}_{\{L_f>\eta_0\}}]
>\frac{2}{3}.
\]
This finishes the proof.}


\begin{thebibliography}{9}

\bibitem{Alp}
L. Alp\"oge, {\it Remark}, note posted at \url{https://alpo.ge}, November 20, 2026; Lean formalization (with Claude) at \url{https://github.com/homeowmorphism/riemann-hypothesis-original}.

\bibitem{BF}\label{BF}
O. Balkanova, D. Frolenkov, {\it Non-vanishing of symmetric square $L$--functions in the weight aspect}, preprint, arXiv:2609.09942.

\bibitem{Blomer}
V. Blomer, {\it On the central value of symmetric square $L$--functions}, Math. Z. \textbf{260} (2008), 755--777.

\bibitem{CSound}\label{CSound}
J. B. Conrey, K. Soundararajan, {\it Real zeros of quadratic Dirichlet $L$--functions},
Invent. Math. \textbf{150} (2002), 1--44.

\bibitem{De}
P. Deligne, {\it La conjecture de Weil. I}, Publ. Math. Inst. Hautes \'Etudes Sci. \textbf{43} (1974), 273--307.

\bibitem{GJ}
S. Gelbart, H. Jacquet, {\it A relation between automorphic representations of $\mathrm{GL}(2)$ and $\mathrm{GL}(3)$}, Ann. Sci. \'Ecole Norm. Sup. \textbf{11} (1978), 471--542.

\bibitem{GR}\label{GR}
 I. S. Gradshteyn, I. M. Ryzhik, {\it Table of integrals, series, and products}, Academic Press, New York
(1965).
\bibitem{Guo}
J. Guo, \emph{On the positivity of the central critical values of automorphic
$L$-functions for $\mathrm{GL}(2)$}, Duke Math. J. \textbf{83} (1996),
157--190.

\bibitem{IK}
H. Iwaniec, E. Kowalski, {\it Analytic number theory}, Amer. Math. Soc. Colloq. Publ. \textbf{53}, American Mathematical Society, Providence, RI, 2004.

\bibitem{ILS}
H. Iwaniec, W. Luo, P. Sarnak,
\emph{Low lying zeros of families of $L$--functions},
Publ. Math. Inst. Hautes {\'E}tudes Sci. \textbf{91} (2000), 55--131.
\bibitem{iwaniec-sarnak}\label{iwaniec-sarnak}
H. Iwaniec, P. Sarnak, {\it Dirichlet $L$--functions at the central point}, Number theory in progress, Vol. 2 (Zakopane-Ko\'scielisko, 1997), de Gruyter, Berlin, 1999, 941--952.
\bibitem{KatokSarnak}
S. Katok, P. Sarnak, \emph{Heegner points, cycles and Maass forms},
Israel J. Math. \textbf{84} (1993), 193--227.
\bibitem{KS}
J.~P.~Keating, N.~C.~Snaith,
\emph{Random matrix theory and $L$--functions at $s=1/2$},
Comm. Math. Phys. \textbf{214} (2000), 91--110.
\bibitem{Kh}\label{Kh}
R. Khan, {\it Non-vanishing of the symmetric square $L$--function at the central point}, Proc. London Math. Soc.
\textbf{100} (2010), 736--762.
\bibitem{KZ}
W. Kohnen, D. Zagier,
\emph{Values of $L$--series of modular forms at the center of the critical strip},
Invent. Math. \textbf{64} (1981), 175--198.
\bibitem{LR}
E. Lapid, S. Rallis,
\emph{On the nonnegativity of $L(\frac{1}{2},\pi)$ for $\mathrm{SO}_{2n+1}$},
Ann. of Math. \textbf{157} (2003), 891--917.
\bibitem{LS}
D.~Lesesvre, A.~I.~Suriajaya,
\emph{A connection between low-lying zeros and central values of $L$--functions},
preprint, arXiv:2605.12688.
\bibitem{RS24}
M.~Radziwi{\l}{\l}, K.~Soundararajan,
\emph{Conditional lower bounds on the distribution of central values in families of $L$--functions},
Acta Arith. \textbf{214} (2024), 481--497.
\bibitem{Selberg}
A.~Selberg,
\emph{On the zeros of Riemann's zeta-function},
Skr. Norske Vid.-Akad. Oslo I. \textbf{1942} (1942),
59~pp.
\bibitem{S}\label{S}
A. Selberg, {\it Note on a paper by L. G. Sathe},
J. Indian Math. Soc. \textbf{18} (1954), 83--87.
\bibitem{Sh}\label{Sh}
G. Shimura, {\it On the holomorphy of certain Dirichlet series}, Proc. London Math. Soc. \textbf{31} (1975), 79--98.
\bibitem{Sound}\label{Sound} K. Soundararajan, {\it Nonvanishing of quadratic Dirichlet L--functions at $s=\frac12$}, Ann. of Math. \textbf{152} (2000),  447--488.
\bibitem{W}
J.-L. Waldspurger,
\emph{Sur les coefficients de Fourier des formes modulaires de poids demi-entier},
J. Math. Pures Appl. \textbf{60} (1981), 375--484.

\end{thebibliography}
\end{document}